\documentclass[11pt]{amsart}
\usepackage{amsthm}          
\usepackage{tikz-cd}
\usepackage{amsmath}
\usepackage{amssymb}
\usepackage{physics}
\usepackage{enumerate}
\usepackage{comment}

\usepackage{mathrsfs}
\usepackage{orcidlink} 
\usepackage[mathlines]{lineno} 

\newtheoremstyle{spaced}%
{6pt}     
{12pt}    
{\itshape} 
{}        
{\bfseries} 
{.}       
{ }       
{}        

\theoremstyle{spaced}
\newtheorem{theorem}{Theorem}[section]
\newtheorem{lemma}[theorem]{Lemma}
\newtheorem{proposition}[theorem]{Proposition}
\newtheorem{corollary}[theorem]{Corollary}
\newtheorem{definition}[theorem]{Definition}

\numberwithin{equation}{section}

\newcommand{\RR}{\mathbb{R}}

\newcommand{\BB}{\textbf{B}}
\newcommand{\clBB}{\overline{\textbf{B}}}

\newcommand{\cl}{\overline}
\newcommand{\Gr}{\operatorname{Gr}}

\newcommand{\CT}{\operatorname{\widehat{\textbf{T}}}}
\newcommand{\CN}{\operatorname{\widehat{\textbf{N}}}}

\newcommand{\NN}{\mathbb{N}}

\newcommand{\dom}{\operatorname{dom}}
\newcommand{\ind}{\mathbf{1}}

\newcommand{\Sel}{\mathsf{Sel}}
\newcommand{\epi}{\operatorname{epi}}

\title[]{Decomposability of Clarke's subdifferential of integral functionals on Lebesgue spaces}
\author{Petar Evgeniev \orcidlink{0009-0000-6071-031X}}
\address{Faculty of mathematics and informatics, Sofia University}
\email{psevgeniev@uni-sofia.bg}

\thanks{ This research was supported by the Bulgarian National Science Fund under Grant No. KP-06-H92/6 (December 8, 2025); and partially supported by Sofia University Grant No. 80-10-31 ( 01.04.2026). 
}



\begin{document}

	\begin{abstract}
		Let $(T,\Sigma,\mu)$ be a complete $\sigma$-finite measure space, let $Y,Z$ be separable reflexive Banach spaces. We study the Clarke-Rockafellar subdifferential of an integral functional $I_f : L^p(T,Y) \times L^r(T,Z) \to \RR \cup\{+\infty\}$ of a normal integrand $f$ and its relation to integrably represented selections of the pointwise subdifferntials of the integrand. If $I_f$ is lower semicontinuous and finite at a fixed $(x_0,y_0)$ and its integrand satisfies \emph{measurable pointwise Lipschitz} assumptions near the values of $(x_0,y_0),$ then an \emph{exact} interchange rules for the subdifferential and integral signs are proven for finite $p,r \in [1,\infty)$ and also for $p=\infty, \, r=1$ under mildly stronger assumptions guaranteeing representability of normals in the $[L^{\infty}]^{*}$ component.
	\end{abstract}
	
		\maketitle

	\section{Introduction}
	Let $(T,\Sigma,\mu)$ be a complete $\sigma$-finite measure space, and let $Y$ and $Z$ be separable reflexive Banach spaces. For a normal integrand $f$ on $T \times Y \times Z.$ Let $(x,y) \in L^p(T,Y) \times L^r(T,Z)$ for $p,r \in [1,\infty)$ of $p=\infty, \, r=1.$ Let $G(x,y):=\int_T f(t,x(t),y(t))\ dd\mu.$ We study when does the Clarke--Rockafellar subdifferential of $G$ at $(x,y)$ consists precisely of the functionals which are integrably represented pointwise selections of the pointwise subdifferentials $\partial^{\uparrow}f_t(x(t),y(t)).$
	
	In the convex case, Rockafellar established conjugacy and subdifferential formulas for integral functionals \cite{Rockafellar1968IntegralsConvex,Rockafellar1971IntegralsConvexII,Rockafellar1971}. The theory of normal integrands and measurable selections provides a framework for such results \cite{Rockafellar1969MeasurableDependence,Rockafellar1976Integral,CastaingValadier1977}. Related results on convex integral functionals were obtained by Ioffe
	and Tikhomirov \cite{IT69}, Ioffe and Levin \cite{IL72}, and Levin
	\cite{Levin73,Levin75}.
	
	Early nonconvex results for the Clarke generalized gradient of Lipschitz integral functionals were obtained by Aubin and Clarke on $L^p$ spaces \cite{AubinClarke1979ShadowPrices} and by Clarke in $L^\infty$ \cite[Section~5]{Clarke1981}. See also
	\cite[Theorems~2.7.3 and~2.7.5]{ClarkeOld}. See also \cite{Thibault1979}. These Clarke's results in $L^\infty$ give exact equality under pointwise regularity of the integrand. 
	Ioffe \cite{Ioffe1987} subsequently characterized the Clarke subgradients of nonconvex
	integral functionals on $L^\infty$ that admit an $L^1$ density.
	
	For $Y=Z=\RR^n$ and $p,r \in [1,\infty)$
	
	We consider products $L^p(T,Y) \times L^r(T,Z)$ with $p,r \in [1,\infty),$ as well as $L^\infty(T,Y)\times L^1(T,Z).$ In both cases we assume the the integral functional to be property (equivalently we study normal integral functionals and their upper integral). We assume that the $G$ is finite and lower semicontinuous at the reference point. For finite exponents, a.e. local Lipschitz continuity of $f_t$ at $(x(t),y(t))$ gives equality as long as $\partial^{\uparrow}G(x,y) \neq \emptyset.$ In case $p=\infty, \, r=1,$ we assume the integrand to be locally Lipschitz in the first variable with summable Lipschitz constant, whereas the Lipschitz constant for the second variable is just measurable.
	
	On $L^p(T,\RR^n), p \in (1,\infty)$ Giner \cite{Giner1998} bounded the Clarke--Rockafellar directiona derivative by the integral of the pointwise derivatives under a lower growth condition. It follows that every subgradient is an $L^{p'}$-selection of the pointwise subdifferentials. Giner \cite[Theorem~3.3]{Giner2017ClarkeLimiting} proved exact equality in separable $L^p(T,\RR^n), \, p \in(1,\infty)$ over an atomless measure. He assume a lower $p$-growth bound, local Lipschitz continuity of $f_t$ at $x(t)$ for a.e. $t \in T$ and a nonempty subdifferential of the integral functional. Giner and Penot \cite{GinerPenot2018} obtained exact subdifferential formulas on $L^p(T,Y), \, p \in [1,\infty)$ under various pointwise regularity assumptions on the integrand. See also \cite{Giner2007}, \cite{Giner2009}, \cite{Giner2012} and \cite{Penot2011ImageSpace}.
	
	The proofs in this paper use an argument of Giner \cite[Proposition~3.2., Lemma~3.2., and Proposition~3.4]{Giner1998} together with the decomposition results for decomposable sets developed in \cite{Evgeniev2026}. We state that results below and an argument for proving $\text{weak}^{*}$ closedness of certani cone of regular normals of Krastanov--Ribarska \cite[Lemma~2.4.]{KrastanovRibarska2020Bolza}.
	
	\begin{theorem}[Theorem 1.1 in \cite{Evgeniev2026}]
		Let $p,r \in [1,\infty),$ let $(T,\Sigma,\mu)$ be a complete $\sigma$-finite measure space, let $Y,Z$ be separable Banach spaces, let $S : T \rightrightarrows Y \times Z$ be measurable multifunction with nonempty closed values and fix $(x,y) \in \Sel_{p,r}(S).$ Then
		\begin{align*}
		\CT&_{\Sel_{p,r}(S)}(x,y) \\
		&=\{(u,v) \in L^p(T,Y) \times L^r(T,Z) : (u(t),v(t)) \in \CT_{S(t)}(x(t),y(t)) \, \text{a.e.} \}.
		\end{align*}
		If moreover $Y,Z$ are reflexive and $1/p + 1/p'=1 = 1/r + 1/r',$ then
		\begin{align*}
			\CN&_{\Sel_{p,r}(S)}(x,y) \\
			&=\{(\xi,\eta) \in L^{p'}(T,Y^{*}) \times L^{r'}(T,Z^{*}) : (\xi(t),\eta(t)) \in \CN_{S(t)}(x(t),y(t)) \, \text{a.e.} \}.
		\end{align*}
	\end{theorem}
	
	\begin{corollary}[Corollary 1.3 in \cite{Evgeniev2026}]
		Let $(T,\Sigma,\mu)$ be a complete $\sigma$-finite measure space, let $Y,Z$ be separable Banach spaces, let $F : T \times Y \rightrightarrows Z$ and $(x,y) \in \Sel_{\infty,1}\{t \mapsto \Gr F(t,.)\}$ be fixed. Assume
		\begin{enumerate}[(i)]
			\item $(t,y) \mapsto F(t,y)$ is $\Sigma \otimes \mathcal{B}(Y)$-measurable;
			
			\item $\Gr F(t,\cdot)$ is closed for a.e. $t \in T;$
			
			\item $F$ is locally integrably Lipschitz at $x,$ in the sense that there exist $\rho >0$ and a summable $L : T \rightarrow [0,+\infty)$ such that
			$F(t,y') \subset F(t,y'') + L(t) \norm{y' - y''}_{Y} \clBB_{Z}$ for almost all $t \in T$ and every $y', \, y'' \in x(t) + \rho \clBB_{Y}.$
		\end{enumerate}
		Then $\CT_{\Sel_{\infty,1}\{t \mapsto \Gr F(t,\cdot)\}}(x,y) = \Sel_{\infty,1}\{t \mapsto \CT_{\Gr F(t,\cdot)}(x(t),y(t))\}.$
		
		If moreover $Y,Z$ are reflexive, then for $\xi \in L^1(T,Y^{*}), \, \eta \in L^\infty(T,Z^{*})$ it holds $(J_1 \xi ,\eta) \in \CN_{\Sel_{\infty,1}\{t \mapsto \Gr F(t,\cdot)\}}(x,y)$ if and only if 
		$$(\xi(t),\eta(t)) \in \CN_{\Gr F(t,\cdot)}(x(t),y(t)) \hspace{0.2cm} \text{for a.e. $t \in T.$}
		$$
		Consequently
		\begin{align*}
			\CN&_{\Sel_{\infty,1}\{t \mapsto \Gr F(t,\cdot)\}}(x,y) \\
			&= \cl{\left\{ (J_1 \xi, \eta) : 
				\begin{array}{l}
					\xi \in L^1(T,Y^{*}), \, \eta \in L^\infty(T,Z^{*}), \\
					(\xi(t),\eta(t)) \in \CN_{\Gr F(t,\cdot)}(x(t),y(t)) \, \text{a.e.}
				\end{array}
				\right\}}^{w_{*}},
		\end{align*}
		where the closure is in the $\text{weak}^{*}$ topology in $X^{*},$ with $X:=L^\infty(T,Y) \times L^1(T,Z).$
	\end{corollary}
	
	We'll employ them into the problem described in the first part of the Introduction.
	
	\section{Preparatory Results for Integral functionals}
	
	The following lemma is due to E. Giner. More precisely it is based on Lemma 3.3, Proposition 3.4 in \cite{Giner1998}.
	\begin{definition}
		We say that the bounded linear map between normed spaces $A : X_0 \to X$ is relatively open in $C \subset X_{0}$ at $x$ if for each $\{y_n\}_{n \in \NN} \subset A[C],$ with $y_n \to A(x),$ there exists $x_n \in C \cap A^{-1}(y_n)$ such that $x_n \to x.$ 
	\end{definition}
	
	\begin{lemma}[Giner's lemma]
	\label{lemma:the-Giner-lemma}
	Let $X_{0}$ e a Banach space of measurable functions on a complete $\sigma$-finite measure space $(T,\Sigma,\mu)$ such that $\norm{\ind_{B} z}_{X_0} \leq \norm{z}_{X_0}$ for all $B \in \Sigma.$
	Let $C \subset X_0 \times L^1(T,\RR)$ be closed and decomposable (in the sense of Definition 
	$$A  : X_0 \times L^1(T,\RR) \to X_0  \times \RR, \hspace{0.2cm} A(z,r):=\left(z,\int_T r \dd \mu\right)$$
	and $H(z):=\inf_{(z,r) \in C} \int_T r  \dd \mu.$
	If $(z_0,r_0) \in C, \, c_0 = \int_T r_0 \dd \mu = H(z_0) < \infty$ and $H$ is lower semicontinuous at $z_0,$ then
	\begin{enumerate}[(a)]
		\item $A$ is relatively open in $C$ at $(z_0,r_0);$ 
		
		\item $A \CT_{C}(z_0,r_0) \subset \CT_{A[C]}(A(z_0,r_0));$
		
		\item $A^{*}\CN_{A[C]}(A(z_0,r_0)) \subset \CN_{C}(z_0,r_0),$ where $A^{*}(p,\lambda)=(p,\lambda \ind_{T})$ is the adjoint operator of $A.$
	\end{enumerate}
	\end{lemma}
	\begin{proof}
	(a) Let $(z_k,c_k) \in A[C]$ converge to this $(z_0,c_0) \in A[C],$ and choose $(z_k,r_k) \in C$ with $c_k = \int_T  r_k \dd \mu.$ Set 
	$$B_k :=\{t \in T : r_k(t) < r_0 (t)\} \hspace{0.2cm} \text{and} \hspace{0.2cm} (\widetilde{z}_k,\widetilde{r_k}) := \ind_{B_k} (z_k, r_k) + \ind_{T \setminus B_k}(z_0,r_0).$$
	Then $\norm{\widetilde{z_k}-z_0}_{X_0} \leq \norm{\ind_{B_k}(\widetilde{z_k} -z_0)}_{X_0} \leq \norm{z_k - z_0}_{X_0} \to 0.$
	Decomposability of $C$ ensures that $(\widetilde{z}_k, \widetilde{r}_k)$ belongs to $C.$ Note that $\widetilde{r}_k(t)$ equals either $r_k(t)$ if $r_k(t) < r_0(t)$ or $r_0(t)$ if $r_k(t) \geq r_0(t).$ That is $\widetilde{r}_k(t)=\min\{r_k(t),r_0(t)\} = r_k - (r_k - r_0)_{+},$ where we denote $(a)_{+}=\max\{0,a\}.$ 
	Therefore
	$$
	H(\widetilde{z}_k) = \inf_{ \{r : (\widetilde{z_k},r) \in C \}} \int_T r \dd\mu \leq \int_T \widetilde{r}_k \dd \mu  = c_0 - \norm{(r_0 - r_k)_{+}}_{L^1}
	$$
	Since $z_k \to z_0$ and $H(z_0)=c_0,$ lower semicontinuity of $H$ at $z_0$ yields
	$$
	H(z_0) \leq \liminf_{k \to \infty} H(\tilde{z_k}) \leq H(z_0)-\limsup_{k \to \infty} \norm{(r_0 - r_k)_{+}}_{L^1}
	$$
	and prove $\norm{(r_0 - r_k)_{+}}_{L^1} \to 0.$
	Finally, use the elementary scalar identity $|a|=a + 2(-a)_{+}$ with $a:=r_k(t)-r_0(t),$ which upon integration yields
	\begin{align*}
	\norm{r_k - r_0}_{L^1} &= \int_{T} (r_k - r_0) \dd \mu + 2 \int_{T} (r_0 - r_k)_{+} \dd \mu  \\
	&= (c_k - c_0) + 2 \norm{(r_0 - r_k)_{+}}_{L^1} \to 0.
	\end{align*}
	This proves that $A$ is relatively open in $C$ at $(z_0,r_0).$ 
	
	(b) This holds for arbitrary relatively open bounded linear maps and is the content of Lemma 3.3. in \cite{Giner1998}. Let $v \in \CT_{C}(z_0,r_0).$ To show that $Av \in \CT_{A[C]}(A(z_0,r_0))$ take arbitrary $\{y_n\}_{n \in \NN} \subset A[C]$ with $y_n \to A(z_0,r_0), \, \tau_n \searrow 0.$ By relative openness take $c_n \in C$ with $A c_n = y_n$ and $c_n \to (z_0, r_0).$ 
	Since $v \in \CT_{C}(z_0,r_0),$ there exists $v_n \to v$ s.t. $c_n + \tau_n v_n \in C$ for every $n \in \NN.$ Therefore $y_n+\tau_n A v_n = A(c_n + \tau_n  v_n) \in A[C]$ and $Av_n \to A v.$ Therefore $Av \in \CT_{A[C]}(A(z_0,r_0)).$
	
	(c) Let $\Lambda \in \CN_{A[C]}(A(z_0,r_0));$ then $\left<\Lambda,v \right> \leq 0$ for every $v \in \CT_{A[C](A(z_0,r_0))}.$ The inclusion in (b) guarantees that $Av \in \CT_{A[C]}(A(z_0,r_0))$ whenever $v \in \CT_{C}(z_0,r_0).$ Therefore $\left<A^{*} \Lambda, v \right>=\left<\Lambda, Av\right> \leq 0$ for every $v \in \CT_{C}(z_0,r_0).$ That is $A^{*} \Lambda \in \CN_{C}(z_0,r_0).$ And to compute $A^{*}$ simply write $\Lambda=(\Xi,\lambda)$ and
	$$
	\left<A^{*}(\Xi,\lambda),(z,r)\right> = \left<(\Xi,\lambda), A(z,r)\right>  = \left<\Xi,z\right> + \int_T \lambda r \dd \mu = \left< (\Xi,\lambda \ind_T),(z,r) \right>.
	$$
	\end{proof}
	
	\begin{lemma} \label{lemma:change-of-variables}
		Let $X_0$ be a Banach space of measurable function on the complete $\sigma$-finite measure space $(T,\Sigma,\mu),$ such that $\ind_{B}z \in X_0, \, \norm{\ind_B z} \leq \norm{z}$ for $z \in X_0, \, B \in \Sigma.$ Fir arbitrary $B \in \Sigma$ and denote $P_{B}z:=\ind_{B}z, \, X_{B}:=P_{B}[X_0].$
		Then
		\begin{enumerate}[(a)]
			\item $P_B : X_0 \to X_0$ is bounded linear projection with $\norm{P_{B}}_{\operatorname{op}} \leq 1;$
			
			\item $U: X_B \times X_{T \setminus B} \to X_0, \, U(w_{B},w_{T \setminus B}):=w_{B} + w_{T \setminus B}$ is bounded linear bijection with bounded inverse $U^{-1}z=(P_{B}z, P_{T \setminus B}z);$
			
			\item Its conjugate operator $U^{*}\zeta = (\zeta_{|X_{B}}, \zeta_{|X_{T \setminus B}})$ is bounded linear bijection with bounded inverse $(U^{*})^{-1}(\alpha,\beta)=\alpha \circ P_{B} + \beta \circ P_{T \setminus B}.$
		\end{enumerate}
	\end{lemma}
	\begin{proof}
		The assumption that restricting the support of vectors in $X_0$ is nonexpansive guarantees that the linear projection $P_B$ is bounded and $\norm{P_B}_{\text{op}} \leq 1.$ Then $X_B:=P_B[X_0]$ and $X_{T \setminus B}:=P_{T \setminus B}[X_0]$ are closed subspaces of $X_0.$ Further $X_0$ identifies with $X_B \times X_{T\setminus B}$ through 
		$$U : X_B \times X_{T \setminus B} \to X_0, \hspace{0.2cm} \text{defined as} \hspace{0.2cm} U(w_B,w_{T \setminus B}):=w_{B}+w_{T \setminus B},
		$$ 
		for arbitrary $w_B$ supported on $B$ and $w_{T \setminus B}$ supported on $T \setminus B.$
		Its straightforward to check that the inverse map simply restricts any vector to its component spaces $U^{-1}z=(P_B z, P_{T \setminus B}z).$
		To compute the conjugate operator, let $\zeta \in X_{0}^{*}$ and write $$
		\left<U^{*} \zeta, (w_B, w_{T \setminus B}) \right> = \left< \zeta, w_{B} + w_{T \setminus B}\right> = \left< \zeta , w_B \right> + \left<\zeta, w_{T \setminus B} \right>.
		$$
		That is $U^{*} \zeta =(\zeta_{|X_B}, \zeta_{|X_{T \setminus B}}).$ It is routine to check that
		$$(U^{*})^{-1}(\xi_B, \eta_{T \setminus B})=\xi_B \circ P_B + \eta_{T \setminus B} \circ P_{T \setminus B}, \hspace{0.2cm} (\xi_B, \eta_{T \setminus B}) \in X_{B}^{*} \times X_{T \setminus B}^{*}.$$
	\end{proof}
	The following fact in the general Banach space setting is folklore. See \cite{Ioffe2012}, also condition (C4) and the comment aftter it in \cite{NgaiTronTinh2017}.
	
	Rockafellar proved it in the case of finite dimensional spaces in Proposition 2.5. of \cite{Rockafellar1985}. See also Proposition 10.5 in \cite{RockafellarWets1998}.
	\begin{lemma} \label{lemma:exact-rule-arbitrary-sum-in-Banach-spaces}
		Suppose, for $i=1,2,$ that $X_i$ are Banach spaces and $f_i : X_i \to \RR \cup \{+\infty\}$ are lower semicontinuous at $x_i$ with $f_i(x_i) < +\infty.$ If $F(x_1,x_2):=f_1(x_1) + f_2(x_2),$ then $\partial^{\uparrow} F (x_1,x_2) = \partial^{\uparrow}f_1(x_1) \times \partial^{\uparrow}f_2(x_2).$
	\end{lemma}
	\begin{proof} 	
		We use the maximum norm on product spaces below.
		We'll first prove $\partial^{\uparrow}F(x_1,x_2) \supset \partial^{\uparrow}f_1(x_1) \times \partial^{\uparrow}f_2(x_2).$ Assume to the contrary, that for some $\xi_{i} \in \partial^{\uparrow}f_i(x_i),$ there exist $(u_1,u_2,\alpha)$ belonging to $\CT_{\epi F}(x_1,x_2,F(x_1,x_2))$ such that
		$$
		d:=\left< (\xi_1,\xi_2,-1), (u_1,u_2,\alpha) \right>=\left<\xi_1,u_1\right> + \left<\xi_2,u_2\right> - \alpha >0.
		$$
		If we set $b_i:=\left<\xi_i, u_i\right> - \frac{d}{4},$ then $b_1+b_2 = \alpha + \frac{d}{2}$ and since 
		$$
		\left<(\xi_i, -1),(u_i,b_i)\right>=\left<\xi_i,u_i\right> - b_i = \frac{d}{4}>0,
		$$ 
		we infer $(u_i,b_i) \notin \CT_{\epi f_i}(x_i, f_i(x_i))$ for $i=1,2.$ The Clarke tangent cones to $\epi f_i$ and to $\cl{\epi f_i}$ (at $(x_i,f_i(x_i))$) coincide. Treiman's lemma applied to $\cl{\epi f_i}$ therefore supplies $\varepsilon_i >0$ such that
		\begin{align} \label{eq:TR}
			\forall \delta>0, \, \exists (v_i,s_i) &\in \cl{\epi f_i} \cap \left[ (x_i,f_i(x_i)) + \delta \clBB_{X_i \times \RR} \right], \, \lambda_i >0 \\
			\emptyset &= \cl{\epi f_i} \cap \left[ (v_i, s_i) + (0,\lambda_i) \left( (u_i,b_i) + \varepsilon_i \clBB_{X_i \times \RR} \right) \right]. \notag
		\end{align}
		Choose $0<\varepsilon < \min \{\varepsilon_1,\varepsilon_2, \frac{d}{2}\}$ and let $\delta,\lambda>0$ be supplied from the infinitesimal definition of $(u_1,u_2, \alpha) \in \CT_{\epi F}(x_1,x_2,F(x_1,x_2))$ for this $\varepsilon>0.$  Using (\ref{eq:TR}) choose $(\cl{y}_i, \cl{r}_i) \in \cl{\epi f_i} \cap \left( (x_i, f_i(x_i))  + \frac{\delta}{3}\clBB \right)$ and $\lambda_i > 0$ s.t.
		\begin{equation}\label{eq:realized-TR}
			\emptyset = \cl{\epi f_i} \cap \left[ (\cl{y}_i, \cl{r}_i) + (0,\lambda_i) \left( (u_i, b_i) + \varepsilon_i \clBB_{X_i \times \RR} \right) \right].
		\end{equation}
		Fix $0<\tau < \min\{\lambda,\lambda_1,\lambda_2\}.$ For each $i=1,2,$ choose $(y_i,r_i) \in \epi f_i$ such that $\norm{(y_i,r_i) - (\cl{y}_i, \cl{r}_i)} < \min \{ \delta/6, \tau ( \varepsilon_i - \varepsilon)\}.$ Each $(y_i,r_i)$ is then strictly within $\delta/2$ of $(x_i,f_i(x_i)),$ so $|r_1+r_2 - F(x_1,x_2)|< \delta.$
		Notice that by construction
		\begin{equation}\label{eq:nearby-epiF}
			(y_1,y_2, r_1 + r_2) \in \epi F \cap \left( (x_1,x_2, F(x_1,x_2)) + \delta \clBB_{X_1 \times X_2 \times \RR} \right).
		\end{equation}
		Now (\ref{eq:nearby-epiF}) and the choice of $\delta,\lambda>0$ from the tangency of $(u_1,u_2,\alpha)$ with $\varepsilon>0$ supply $(u_{1}',u_{2}',\alpha') \in (u_1,u_2,\alpha) + \varepsilon \clBB_{X_1 \times X_2 \times \RR}$ such that
		$$
		(y_1,y_2, r_1 + r_2) + \tau (u_{1}',u_{2}',\alpha') \in \epi F.
		$$
		Equivalently
		\begin{equation}\label{eq:big-star}
			f_1(y_1 + \tau u_{1}') + f_2(y_2 + \tau u_{2}') \leq r_1 + r_2 + \tau \alpha'.
		\end{equation}
		Finally, consider the point 
		$
		p_i := (y_i, r_i) + \tau (u_{i}',b_i).
		$
		Since $\norm{u_{i}'-u_i} \leq \varepsilon,$ we have
		\begin{align*}
			\norm{p_i - (\cl{y}_i, \cl{r}_i) - \tau (u_i, b_i)} &\leq \norm{(y_i, r_i) - (\cl{y}_i, \cl{r}_i)} + \tau \norm{u_{i}' - u_i} \\
			&< \tau ( \varepsilon_i - \varepsilon) + \tau \varepsilon = \tau \varepsilon_i.
		\end{align*}
		Thus $p_i \in (\cl{y}_i,\cl{r}_i) +(0,\lambda_i)((u_i,b_i) + \varepsilon_i \clBB ).$
		
		By (\ref{eq:realized-TR}), $p_i \notin \cl{\epi f_i}$ so $p_i \notin \epi f_i,$  i.e. $f_i(y_i + \tau u_{i}') > r_i + \tau b_i.$ Summing those inequalities over $i=1,2$ and combining the result with (\ref{eq:big-star}) we obtain
		\begin{align*}
			r_1 + r_2 + \tau (b_1 + b_2)  < f_1(y_1 + \tau u_{1}') + f_2(y_2 + \tau u_{2}') \leq r_1 + r_2 + \tau \alpha'.
		\end{align*}
		Uppon cancellation, using $\norm{\alpha'-\alpha} \leq \varepsilon$ and the choice of $b_1+b_2,$ we obtain 
		$$
		\alpha + \frac{d}{2}=b_1 + b_2  < \alpha ' \leq \alpha + \varepsilon < \alpha + \frac{d}{2},
		$$
		a contradiction proving $\partial^{\uparrow}f_1(x_1) \times \partial^{\uparrow}f_2(x_2) \subset \partial^{\uparrow}F(x_1,x_2).$
		
		To prove $\partial^{\uparrow}F(x_1,x_2) \subset \partial^{\uparrow}f_1(x_1) \times \partial^{\uparrow}f_2(x_2)$ it is sufficient to prove
		\begin{align}
			(u_1,b) \in \CT_{\epi f_1}(x_1,f_1(x_1)) &\Longrightarrow (u_1,0,b) \in \CT_{\epi F}(x_1,x_2,F(x_1,x_2));  \label{eq:one-small-star} \\
			(u_2,b) \in \CT_{\epi f_2}(x_2,f_2(x_2)) &\Longrightarrow (0,u_2,b) \in \CT_{\epi F}(x_1,x_2,F(x_1,x_2)), \label{eq:two-small-star}
		\end{align}
		since then for arbitrary $(\xi_1,\xi_2) \in \partial^{\uparrow}F(x_1,x_2)$ it holds
		$$
		\left< \xi_1, u_1 \right> + \left<\xi_2, u_2\right> - b \leq 0, \hspace{0.2cm} \forall (u_1,u_2,b) \in \CT_{\epi F}(x_1,x_2,F(x_1,x_2)).
		$$
		In particular (\ref{eq:one-small-star}) and (\ref{eq:two-small-star}) yield
		$$
		\left<\xi_i,u_i \right> - b \leq 0, \hspace{0.2cm} \forall (u_i,b) \in \CT_{\epi f_i}(x_i,f_i(x_i)), \, \, i=1,2
		$$
		and thus $\xi_i \in \partial^{\uparrow}f_i(x_i)$ for $i=1,2.$
		
		We dedicate the rest of the proof to (\ref{eq:one-small-star}). The proof of (\ref{eq:two-small-star}) is symmetric. Let $(u_1,b) \in \CT_{\epi f_1}(x_1,f_1(x_1))$ and $\varepsilon>0$ be arbitrary, and let $\delta_1,\lambda_1>0$ be supplied from the infinitesimal definition for the tangency of $(u_1,b)$ with that $\varepsilon.$ Pick $\eta \in (0,\frac{\delta_1}{3}),$ by the lower semicontinuity at $x_i$ there exist $\delta \in (0,\eta)$ such that 
		$$
		\norm{y_i - x_i} \leq \delta \Longrightarrow f_i(y_i) \geq f_i(x_i) - \eta, \, \, i=1,2.
		$$
		Let $(y_1,y_2,s) \in \epi F \cap \left((x_1,x_2, F(x_1,x_2))  + \delta \clBB_{X_1 \times X_2 \times \RR}\right)$ be arbitrary, then $f_i(y_i) < \infty$ and
		\begin{align*}
			f_1(x_1) - \eta \leq f_1(y_1) \leq s - f_2(y_2) &\leq (F(x_1,x_2) + \eta) - f_2(y_2) \\
			&\leq (F(x_1,x_2)+ \eta) - (f_2(x_2) - \eta) \\
			&=f_1(x_1)+2\eta.
		\end{align*}
		In the estimate above we used $(y_1,y_2,s) \in \epi F$ for $f_1(y_1)+f_2(y_2) \leq s;$ then the fact that $X_1 \times X_2 \times \RR$ is normed with the maximum norm and so $\max\{\norm{y_1 - x_1}, \norm{y_2 -x_2}, |s - F(x_1,x_2)|\} \leq \delta$ by construction, yielding $s -F(x_1,x_2) \leq |s - F(x_1,x_2)| \leq \delta<\eta$ and so $s \leq F(x_1,x_2)+\eta;$ and the last estimate is simply  lower semicontinuity of $f_2$ at $x_2.$ 
		Whence
		$$
		f_1(x_1) - \eta \leq s - f_2(y_2) \leq f_1(x_1) + 2 \eta \Longrightarrow |s - (f_1(x_1)+f_2(y_2))| \leq 2 \eta,
		$$
		which together with $\norm{y_1 - x_1} \leq \delta < \eta$ gives
		$$
		\max\{ \norm{y_1 - x_1}, | s - (f_1(x_1) + f_2(y_2) )\} \leq 2 \eta < \delta_1
		$$
		and proves $(y_1, s - f_2(y_2)) \in \epi f_1 \cap \left( (x_1,f_1(x_1)) + \delta_1 \clBB_{X_1 \times \RR} \right).$ Therefore, for every $\tau \in (0,\lambda_1],$ tangency supplies us with $(u_{1}',b') \in (u_1,b) + \varepsilon \clBB_{X_1 \times \RR}$ such that $(y_1 , s - f_2(y_2)) + \tau (u_{1}',b') \in \epi f_1;$ equivalently
		
		$$
		f_1(y_1 + \tau u_{1}') \leq (s- f_2(y_2)) + \tau b'.
		$$
		Adding $f_2(y_2)$ to the last estimate reads $F(y_1 + \tau u_{1}', y_{2}) \leq s + \tau b',$ or equivalently $(y_1, y_2, s) + \tau (u_{1}',0,b') \in \epi F,$ witnessing
		$$
		\epi F \cap  \left[ (y_1,y_2, s) + \tau \left( (u_1,0,b) + \varepsilon \clBB_{X_1 \times X_2 \times \RR} \right) \right] \neq \emptyset, \hspace{0.2cm} \forall \tau \in (0,\lambda_1].
		$$
		Therefore $(u_1,0,b) \in \CT_{\epi F}(x_1,x_2,F(x_1,x_2))$ and the proof of (\ref{eq:one-small-star}) is completed.
		\end{proof}
		
	Hiai proves that lower semicontinuous functionals, on certain spaces of measurable functions, admit integral representations \cite{Hiai1979}. The key property is additivity on disjointly supported functions.
	
	\begin{lemma} \label{lemma:the-pasting-lemma}
		Let $X_0$ be a Banach space of measurable function on the complete $\sigma$-finite measure space $(T,\Sigma,\mu),$ such that $\ind_{B}z \in X_0, \, \norm{\ind_B z} \leq \norm{z}$ for $z \in X_0, \, B \in \Sigma.$  Fix arbitrary $B \in \Sigma$ and $z_0 \in X_0$ and denote $P_B z:=\ind_{B}z, \, X_B  := P_B[X_0].$ Assume 
		\begin{enumerate}[(i)]
		\item $G : X_0 \to \RR \cup \{+\infty\}$ to be proper lower semicontinuous at $z_0$ with $G(z_0)<\infty;$ 
		
		\item for some $\rho>0$ and $G_B : X_B \to \RR \cup \{+\infty\}, \, G_{T \setminus B} :X_{T \setminus B} \to \RR \cup \{+\infty\}$
		\begin{equation} \label{eq:decomposition-of-G}
			G(z)=G_{B}(P_B z) + G_{T \setminus B}(P_{T \setminus B} z), \hspace{0.2cm} z \in z_0 + \rho \clBB_{X_0}.
		\end{equation}
		\end{enumerate}
		Then
		\begin{enumerate}[(a)]
			\item it holds
			\begin{equation} \label{eq:subdifferential-under-U-change-variable}
				\partial^{\uparrow}(G \circ U)(U^{-1}z_{0})=U^{*} \partial^{\uparrow} G(z_{0}) = \partial^{\uparrow} G_B(P_B z_{0}) \times \partial^{\uparrow} G_{T \setminus B} (P_{T \setminus B}z_{0});
			\end{equation}

			\item for $\Psi, \, \Xi \in \partial^{\uparrow}G(z_0),$ one has $P_{B}^{*} \Psi + P_{T \setminus B}^{*} \Xi \in \partial^{\uparrow}G(z_0);$
			
			\item given a fixed reference $\zeta_0 \in \partial^{\uparrow} G(z_0)$ and $\zeta \in X_{0}^{*},$ with $\zeta_{|X_B} \in \partial^{\uparrow} G_B (P_B z_0),$ it holds
			\begin{equation} \label{eq:pasting-identity}
				P_{B}^{*} \zeta + P_{T\setminus B}^{*} \zeta_0 \in \partial^{\uparrow} G(z_0).
			\end{equation}
			
			\item If, moreover, $G$ is lower semicontinuous on a neightbourhood of $z_0,$ then there exists $\delta \in (0,\rho]$ such that for every $z, w \in z_0 + \delta/2 \BB_{X_0}$ and any $\Psi \in \partial^{\uparrow}G(z), \, \Xi \in \partial^{\uparrow}G(w)$ one has
			\begin{equation} \label{eq:general-pasting-normals}
				P_{B}^{*}\Psi + P_{T \setminus B}^{*} \Xi \in \partial^{\uparrow} G( P_B z + P_{T \setminus B}w).
			\end{equation}
		\end{enumerate}
	\end{lemma}
	\begin{proof}
		(a) As $G(z_0)$ is finite, both summands in (\ref{eq:decomposition-of-G}) are finite at the corresponding restrictions of $z_0.$ If $w_B$ and $w_{T \setminus B}$ are sufficiently close to $P_B z_0$ and $P_{T \setminus B} z_0,$ respectively, (\ref{eq:decomposition-of-G}) gives
		\begin{align*}
			G_{B}(w_{B}) &= G(w_{B} + P_{T \setminus B}z_0) - G_{T \setminus B}(P_{T \setminus B}z_0); \\
			G_{T \setminus B}(w_{T \setminus B}) &=G(w_{T \setminus B}+P_{B} z_0) - G_{B}(P_{B}z_0).
		\end{align*}
		Therefore $G_{B}$ and $G_{T \setminus B}$ are lower semicontinuous at $P_{B}z_0$ and $P_{T \setminus B}z_0$ respectively. Indeed, $w_{B} \to P_{B}z_0$ in $X_{B}$ implies $w_{B} + P_{T \setminus B}z_0 \to z_0$ in $X_0;$ the first identity for points $w_{B}$ sufficiently near $P_{B}z_0$ and lower semicontinuity of $G$ at $z_0$ yield 
		\begin{align*}
			\liminf_{w_{B} \to P_{B}z_0} G_{B}(w_{B}) &= \liminf_{w_{B} \to P_{B}z_0} \left( G(w_{B} + P_{T \setminus B}z_0) - G_{T \setminus B}(P_{T \setminus B}z_0) \right) \\
			&\geq G(z_0) - G_{T \setminus B}(P_{T \setminus B}z_0) \\
			&=G_{B}(P_{B}z_0),
		\end{align*}
		where the subtracted quantity is finite as $G_{B}(P_{B}z_0)+G_{T \setminus B}(P_{T \setminus B}z_0)=G(z_0) < +\infty.$
		Therefore $G_{B}$ is proper lower semicontinuous at $P_{B}z_0.$ Similarly for $G_{T \setminus B}.$
		
		Moreover, if $(w_{B},w_{T \setminus B})$ is sufficiently close to $U^{-1}z_0=(P_B z_0, P_{T \setminus B}z_0),$ we have
		$(G \circ U)(w_B, w_{T \setminus B})=G(w_B + w_{T \setminus B})=G_{B}(w_B)+G_{T \setminus B}(w_{T \setminus B}).$ The subdifferential is determined locally, and we can apply Lemma \ref{lemma:exact-rule-arbitrary-sum-in-Banach-spaces} to the lower semicontinuous functions $f_1:=G_B, \, f_2:=G_{T \setminus B}$ at $x_1:=P_{B}z_0, \, x_2:=P_{T \setminus B}z_0$ thus $\partial^{\uparrow}(G \circ U)(U^{-1}z_0)=\partial^{\uparrow}G_{B}(P_{B}z_0) \times \partial^{\uparrow}G_{T \setminus B}(P_{T \setminus B}z_0).$  Additionally, the Clarke tangent cone is exact under the action of linear isomorphism, (c.f. Lemma 4.12. in  \cite{AusselDaniilidisThibault2005}). Apply this to the epigraphs using $(w,\alpha) \mapsto (Uw, \alpha).$ We can take their closures, if needed, since this will not change the Clarke tangent cone. This results in $\partial^{\uparrow}(G \circ U)(U^{-1}z_0)= U^{*}\partial^{\uparrow}G(z_0),$ and combining the last two conclusions proves (a).
	
		(b) Let $\Psi, \Xi \in \partial^{\uparrow}G(z_0)$ and put $\Theta:=P_{B}^{*}\Psi + P_{T \setminus B}^{*}\Xi.$ Reminding of Lemma \ref{lemma:change-of-variables}, $U^{*}\Theta = (\Psi_{|X_{B}},\Xi_{|X_{T \setminus B}}).$ Now (a) shows that $U^{*}\Theta$ belongs to $\partial^{\uparrow}G_{B}(P_{B}z_0) \times \partial^{\uparrow}G_{T \setminus B}(P_{T \setminus B}z_0)=U^{*}\partial^{\uparrow}G(z_0).$ Which when followed by $(U^{*})^{-1}$ proves $\Theta \in \partial^{\uparrow}G(z_0).$
		
		(c) Assume $\zeta_0 \in \partial^{\uparrow}G(z_0), \, \zeta \in X_{0}^{*}$ such that $\zeta_{|X_{B}} \in \partial^{\uparrow}G_{B}(P_{B}z_0).$
		For $U^{*}\zeta_0 = (\zeta_{0|X_{B}},\zeta_{0|X_{T \setminus B}}),$ (\ref{eq:subdifferential-under-U-change-variable}) gives $\zeta_{0|X_{T \setminus B}} \in \partial^{\uparrow}G_{T \setminus B}(P_{T \setminus B}z_0).$ In particular both $\partial^{\uparrow}G_{T \setminus B}(P_{T \setminus B}z_0)$ and $\partial^{\uparrow}G_{B}(P_{B}z_0)$ are nonempty, and applying again (a), so is $\partial^{\uparrow}G(z_0).$ Choose $\Psi \in \partial^{\uparrow}G(z_0)$ such that $U^{*}\Psi = (\zeta_{|X_{B}},\zeta_{0|X_{T \setminus B}}).$ Since $\Psi_{|X_{B}}=\zeta_{|X_B},$ we have $P_{B}^{*} \Psi = P_{B}^{*} \zeta.$ Applying (b) with $\Psi$ and $\zeta_0$ then gives
		$$
		P_{B}^{*}\zeta + P_{T \setminus B}^{*} \zeta_0 = P_{B}^{*} \Psi + P_{T \setminus B}^{*}\zeta_0 \in \partial^{\uparrow} G(z_0).
		$$
		
		(d) Choose $\delta \in (0,\rho)$ so small that $G$ is lower semicontinuous at every point of $z_0 + \delta \clBB_{X_0}.$ The decomposition (\ref{eq:decomposition-of-G}) holds on a neightbourhood of every point of $z_0 + \delta \clBB_{X_0}$ and so (a) applies at any base point of this ball, at which $G$ has finite value
		\begin{align*}
		\partial^{\uparrow}(G \circ U)(U^{-1}z)=U^{*}\partial^{\uparrow}G(z)=\partial^{\uparrow}G_{B}(P_{B}z) &\times \partial^{\uparrow}G_{T \setminus B}(P_{T \setminus B}z), \\
		&\hspace{0.2cm} \forall z \in (z_0 + \delta \clBB_{X_0}) \cap \dom G.
		\end{align*}
		
		Let $z,w \in z_0 + \delta/2 \BB_{X_0}$ and $\Psi \in \partial^{\uparrow}G(z), \, \Xi \in \partial^{\uparrow}G(w).$ Since these subdifferentials are nonempty, we implicitly have that $G(z), \, G(w)$ are finite. Put $v:=P_{B}z+P_{T \setminus B}w,$ then
		\begin{align*}
			\norm{v- z_0} &\leq \norm{P_{B}(z-z_0)}+ \norm{P_{T \setminus B}(w-z_0)} \\
			&\leq \norm{z- z_0} + \norm{w - z_0} \\
			&<\delta.
		\end{align*}
		Finitieness of $G(z), \, G(w)$ and the decomposition of $G$ imply the finiteness of $G_{B}(P_{B}z)$ and $G_{T \setminus B}(P_{T \setminus B}w).$ Hence also $G(v)< +\infty.$ 
		
		After we apply (a) at $z$ and $w$ respectively, it holds that $\Psi_{|X_{B}} \in \partial^{\uparrow}G_{B}(P_{B}z)$ and $\Xi_{|X_{T \setminus B}} \in \partial^{\uparrow}G_{T \setminus B}(P_{T \setminus B}w).$
		Using $P_{B}v=P_{B}z$ and $P_{T \setminus B}v=P_{T \setminus B}w$ another application of (a), now at $v,$ yields $(\Psi_{|X_{B}},\Xi_{|X_{T \setminus B}}) \in U^{*}\partial^{\uparrow}G(v).$ Finally, the desired conclusion follows upon applying $(U^{*})^{-1}$ as it proves $P_{B}^{*}\Psi + P_{T \setminus B}^{*}\Xi \in \partial^{\uparrow}G(P_{B}z + P_{T \setminus B}w).$
	\end{proof}
	
	\begin{proposition} \label{proposition:the-lipschitz-case}
		Let $(T,\Sigma,\mu)$ be nonzero $\sigma$-finite measure space and let $X_0$ be a Banach space of measurable functions on it such that $\ind_{B} z \in X_0$ and $\norm{\ind_B z}_{X_0} \leq \norm{z}_{X_0}$ for every $z \in X_0,\, B \in \Sigma.$ Let $O$ be an open neightbourhood of a fixed $z_0 \in X_0$ and let $\Phi : O  \to L^1(T,\RR)$ be Lipschitzian. Let $G: X_0 \to \RR \cup \{+ \infty\}$ be $G(z)=\int_T \Phi(z) \dd \mu$ for $z \in O$ and $+\infty$ outside it. Assume 
		\begin{enumerate}[(i)]
			\item $C \subset X_{0} \times L^1(T,\RR)$ is closed decomposable and
			$$
			C \cap (O \times L^1(T,\RR)) = \{ (z,r) \in O \times L^1(T,\RR) : r \geq \Phi(z) \, \text{a.e.}\};
			$$
			
			\item for every $\Xi \in \widehat{\partial}G(z_0), \, u \in X_0,$ there exist $a \in L^1(T,\RR)$ such that $\left<\Xi,\ind_B u \right> = \int_B a \dd \mu$ for $B \in \Sigma.$
		\end{enumerate}
		Then $\CT_{\epi G}(z_0, G(z_0)) = \CT_{A[C]}(A(z_0,\Phi(z_0))) = A \left[\CT_{C}(z_0, \Phi(z_0))\right].$
	\end{proposition}
	\begin{proof}
	Assumption (ii) follows from the other hypotheses. See Lemma 4.1 of Hiai \cite{Hiai1979} and Lemma 1 of Friedman--Katz \cite{FriedmanKatz1966}. For our purposes (ii) will be immediate so we simply posit it here.
		
	Note that $A[C] \cap (O \times \RR )= \epi G \cap (O \times \RR).$ Indeed, the forward inclusion follows upon integrating the representation in (i). For the reverse inclusion pick $(z,\alpha) \in \epi G \cap (O \times \RR)$ and $q \in L^1(T,[0,\infty))$ with $\int_T q \dd \mu = 1.$ Then $R:=\Phi(z) + (\alpha  - G(z))q \in L^1(T,\RR)$ satisfies $A(z,R)=(z,\alpha)$ and $(z,R) \in C$ by (i). Also by (i), for every $z \in O,$ the infimum defining $H(z)$ in Lemma \ref{lemma:the-Giner-lemma} is attained at $r=\Phi(z).$ Thus $H=G$ on $O,$ and so $H$ is continuous at $z_0.$ Lemma \ref{lemma:the-Giner-lemma} (a) therefore shows $A$ is relatively open in $C$ at $e:=(z_0, \Phi(z_0)).$ Hence conclusion (b) of the same Lemma proves $A \left[\CT_{C}(e)\right] \subset \CT_{A[C]}(Ae).$ It remains to prove the reverse inclusion. 
	
	To prove the conclusin of the theorem it suffices to establish the following claim. Whenever $u \in X_0, \, \Xi \in \widehat{\partial}G(z_0)$ and $a \in L^1(T,\RR)$ satisfy
	\begin{align}
	\left<\Xi,u\right>&=\max_{\theta \in \widehat{\partial}G(z_0)}\left<\theta, u\right>; \label{eq:support-of-subdifferential} \\
	 \left<\Xi,\ind_{B}u\right> &= \int_B a \dd \mu, \hspace{0.2cm} B \in \Sigma, \notag 
	\end{align}
	then it holds
	\begin{equation} \label{eq:sufficient-tangency-reduction}
		(u,a) \in \CT_{C}(z_0,\Phi(z_0)).
	\end{equation}
	Indeed, assume we've proved that claim and $(u,\alpha) \in \CT_{\epi G}(z_0,G(z_0))$ is arbitrary. For this $u \in X_0,$ choose $\Xi \in \widehat{\partial}G(z_0)$ with (\ref{eq:support-of-subdifferential}); assumption (ii) guarantees that $\Xi$ admits integral representation along $u$ by some $a \in L^1(T,\RR)$ as in (ii). Combining this with $(\Xi,-1) \in \CN_{\epi G}(z_0,G(z_0)),$ it holds
	$$
	\alpha \geq \left<\Xi,u\right> = \int_T a \dd \mu.
	$$
	Take $q \in L^1(T,[0,+\infty))$ with $\int_T q \dd \mu =1$ and set $r:= (\alpha - \int_T a \dd \mu) q \geq 0.$ Since $K:=L^1(T,[0,+\infty))$ is a cone we have
	\begin{align*}
	C \cap (O \times L^1(T,\RR)) &+ (\{0\} \times K) \subset C \cap (O \times L^1(T,\RR)) \\
	 &\Longrightarrow \CT_{C}(z_0, \Phi(z_0)) + (\{0\} \times K) \subset \CT_{C}(z_0, \Phi(z_0)).
	\end{align*}
	The premise in the implication above holds in virtue of the representation in (i). Thus
	$$
	(u,a) \in \CT_{C}(z_0, \Phi(z_0)) \Longrightarrow (u, a + r) \in \CT_{C}(z_0,\Phi(z_0)).
	$$
	By construction $(u,\alpha)=A(u,a + r),$ and so we have represented arbitrary element $(u,\alpha)$ of $\CT_{\epi G}(z_0,G(z_0))$ as element of $A\left[  \CT_{C}(z_0,\Phi(z_0))\right],$ which establishes the inclusion.

	The rest of the proof is dedicated to showing (\ref{eq:sufficient-tangency-reduction}) holds for any $u \in X_0, \, \Xi$ and $a$ as there.  Since $G$ is Lipschitz near $z_0,$ it Clarke subdifferential  $\widehat{\partial} G : X_0 \rightrightarrows X_{0}^{*}$ is norm-to-$\text{weak}^{*}$ upper semicontinuous at $z_0.$  Fix arbitrary $\varepsilon>0,$ the set 
	$$
	V_0:=\left\{\theta \in X_{0}^{*} : \left< \theta, u \right> < \varepsilon + \max_{\Theta \in \widehat{\partial} G(z_0)} \left< \Theta, u\right>\right\}
	$$
	is a $\text{weak}^{*}$-open neightbourhood of $\widehat{\partial}G(z_0).$ Thus there exists $\delta>0$ such that $\widehat{\partial}G(v) \subset V_0$ whenever $\norm{v - z_0} < \delta.$ Hence if $\norm{v - z_0} < \delta$ and $\Theta \in \widehat{\partial}G(v),$ it holds 
	$$
	\left< \Theta, u \right>  < \varepsilon + \max_{\psi \in \widehat{\partial}G(z_0)}\left< \psi,u\right>=\varepsilon + \left<\Xi,u\right>.
	$$
	That is
	\begin{equation} \label{eq:upper-semicontinuity-of-subdifferential}
	\norm{v - z_0} < \delta, \hspace{0.2cm} \Theta \in \widehat{\partial} G(v) \Longrightarrow \left<\Theta - \Xi, u\right> < \varepsilon.
	\end{equation}

	Notice that decomposability of $C$ and the local representation in (i) imply $\Phi(\ind_B x + \ind_{T \setminus B} y) = \ind_{B} \Phi(x) + \ind_{T \setminus B} \Phi(y)$ whenever $x,y$ are sufficiently near $z_0$ in $X_0.$ If $x,y$ are sufficiently close to $z_0,$ then $w:=\ind_B x + \ind_{T \setminus B}y$ belongs to $O$ uniformly in $B;$ More precisely, choose $\rho>0$ with $z_0 + 2\rho \clBB_{X_0} \subset O.$ If $\norm{x-z_0}, \norm{y-z_0} \leq \rho$ and $B \in \Sigma,$ put $w:=\ind_B x + \ind_{T \setminus B}y.$ Then $\norm{w-z_0} \leq \norm{x- z_0} + \norm{y-z_0}\leq 2 \rho,$ and so $w \in O$ for every $B \in \Sigma.$ 
	Now we prove the aditivity on disjoint support identity; $(x,\Phi(x)), (y,\Phi(y)) \in C,$ the decomposability of $C$ gives $(w, \ind_B \Phi(x) + \ind_{T \setminus B}\Phi(y)) \in C$ and when combined with $w \in O$ and (i), we have $\Phi(w) \leq \ind_{B} \Phi(x) + \ind_{T\setminus B} \Phi(y)$ a.e. For the reverse inequality, note that $x=\ind_B w + \ind_{T \setminus B} x$ and $(w,\Phi(w)), \, (x,\Phi(x)) \in C.$ Therefore by the decomposability of $C$ 
	$$
	\ind_B (w, \Phi(w)) + \ind_{T \setminus B}(x, \Phi(x)) =(x, \ind_B \Phi(w) + \ind_{T \setminus B} \Phi(x)) \in C.
	$$
	And $x,\, w \in O,$ so the representation in (i) gives $\Phi(x) \leq \ind_{B} \Phi(w) + \ind_{T \setminus B} \Phi(x),$ which is precisely $\ind_{B} \Phi(x) \leq \ind_{B} \Phi(w).$ Similarly as $y=\ind_{B}y + \ind_{T \setminus B} w,$ the points $(w,\Phi(w)), (y, \Phi(y))$ belong to $C$ and $y,\, w \in O,$ it follows $\ind_{T \setminus B} \Phi(y) \leq \ind_{T \setminus B} \Phi(w).$ Adding the two obtained inequalities yields the required reverse inequality. Thus $\Phi$ decomposes locally as in Lemma \ref{lemma:the-pasting-lemma}. It follows $G(z)=G_B(\ind_B z) + G_{T \setminus B}(\ind_{T \setminus B}z)$ whenever $\norm{z-z_0} \leq \rho$ and $B \in \Sigma,$ where $G_B(v):=G(v + \ind_{T \setminus B}z_0) - \int_{T \setminus B}\Phi(z_0) \dd \mu$ and $v \in \ind_{D} X_0.$ Put $\cl{\delta}:=\frac{1}{3}\min\{\delta, \rho\}$ and let $x,y \in X_0$ satisfy $\norm{x-z_0} \leq \cl{\delta}, \norm{y-z_0} \leq \cl{\delta}.$ For every $B \in \Sigma,$ the point $v:=\ind_B x+ \ind_{T \setminus B}y$ satisfies 
	$$
	\norm{v-z_0} =\norm{\ind_B (x-z_0) + \ind_{T \setminus B}(y-z_0)} \leq \norm{x-z_0} + \norm{y-z_0} \leq 2 \cl{\delta}<\rho.
	$$
	Thus all such $x,y,v$ lie in $z_0 + \rho \BB_{X_0} \subset O.$ Since $G$ is continuous and has the above decomposition near each of these points, Lemma \ref{lemma:the-pasting-lemma} (d) applies at $x,y,v$ for every $B \in \Sigma.$ Fix $z \in X_0$ and $\tau >0$ with $\norm{z-z_0}+\tau \norm{u} < \cl{\delta}.$ Now let $B \in \Sigma$ be arbitrary.
	
	The local decomposition of $\Phi,$ proven above, gives
	\begin{equation} \label{eq:G-along-u-B}
		G(z + \tau \ind_B u) - G(z) = \int_B \left[ \Phi(z + \tau u) - \Phi(z)\right] \dd \mu.
	\end{equation}
	If $\ind_B u =0,$ the desired estimate below is immediate because (\ref{eq:support-of-subdifferential}) gives $\int_B a \dd \mu =0.$ Otherwise Lebourg's mean value theorem provides a point $w$ in the segment $(z, z+ \tau \ind_{B}u)$ and a $\zeta \in \widehat{\partial}G(w)$ with 
	$$
	G(z + \tau \ind_{B}u) - G(z) = \tau \left< \zeta. \ind_{B}u\right>.
	$$ 
	Since $\norm{w-z_0} \leq \norm{z-z_0} + \tau \norm{u} < \cl{\delta},$ Lemma \ref{lemma:the-pasting-lemma} (d) applies and yields $\Theta:=\ind_{B}^{*} \zeta + \ind_{T \setminus B}^{*} \Xi \in \widehat{\partial} G( \ind_{B} w + \ind_{T \setminus B}z_0).$ Evidently the new base point lies in the open $\delta$-ball around $z_0$
	$$
	\norm{ (\ind_{B} w + \ind_{T \setminus B}z_0) - z_0} \leq \norm{w -z_0} \leq \norm{z - z_0} + \tau \norm{u} < \cl{\delta} < \delta.
	$$
	Consequently, using (\ref{eq:upper-semicontinuity-of-subdifferential}), (\ref{eq:G-along-u-B}) and the representation of $\Xi$ we estimate
	\begin{align*}
		\int_{B} [ \Phi(z + \tau u) - \Phi(z) - \tau a] \dd \mu &= G(z + \tau \ind_{B}u) - G(z) - \tau \left< \Xi, \ind_{B} u \right> \\
		&= \tau \left< \zeta - \Xi, \ind_{B} u \right> \\
		&=\tau \left< \Theta - \Xi, u \right> \\
		&\leq \tau \varepsilon,
	\end{align*}
	where we also used that by construction $\Theta - \Xi = \ind_{B}^{*} ( \zeta - \Xi).$ Since this holds for arbitrary $B \in \Sigma$ with $z,\tau$ fixed. After we refer to the fact that for any $g \in L^1(T,\RR)$ it holds $\sup_{B \in \Sigma}\int_B g \dd \mu =\int_{T} g_{+} \dd \mu,$ where $g_{+}(t)=\max\{g(t),0\},$ we obtain
	\begin{equation} \label{eq:estimate-for-the-correction-e}
	\norm{(\Phi(z + \tau u) - \Phi(z) - \tau a)_{+}}_{L^1} \leq \tau \varepsilon.
	\end{equation}
	Finally the claim $(u,a) \in \CT_{C}(z_0,\Phi(z_0))$ follows by observing that $\varepsilon>0$ was chosen arbitrary and for any $(z,r) \in C$ within $\cl{\delta}/2$ of $(z_0,\Phi(z_0))$ and for any 
	$$
	0 <\tau < \frac{\cl{\delta}}{2(1+\norm{u})}
	$$
	it holds
	$$
	C \cap \left[ (z,r) + \tau ( (u,a) + \varepsilon \clBB_{X_0 \times L^1(T,\RR)}) \right] \neq  \emptyset,
	$$
	as witnessed by the fact that $(z,r) + \tau \left( (u,a) + (0,e) \right) \in C,$ where 
	$$
	e:=\frac{1}{\tau}.(\Phi(z + \tau u) - \Phi(z) - \tau a)_{+}.
	$$ 
	Indeed (\ref{eq:estimate-for-the-correction-e}) reads $\norm{e}_{L^1(T,\RR)} \leq \varepsilon$ and, as long as $z + \tau u \in O,$ the inclusion $(z,r) + \tau ((u,a) + (0,e)) \in C$ follows precisely whenever
	\begin{align*}
		r + \tau(a + e) &= r + \tau a + (\Phi(z+ \tau u) - \Phi(z) - \tau a)_{+} \\
		&\geq \Phi(z + \tau u),
	\end{align*}
	which certainly is the case.
	\end{proof}
	
	The author's inspiration in the argument proving $\text{weak}^{*}$-closedness of the set of represented (regular) normals is inspired by Lemma 2.4. of Krastanov-Ribarska \cite{KrastanovRibarska2020Bolza}.
	
	\section{Integral functionals on $L^\infty \times L^1$}

		\begin{theorem} \label{theorem:infty-one-theorem}
		Let $(T,\Sigma,\mu)$ be a complete $\sigma$-finite measure space, let $Y,Z$ be separable reflexive Banach spaces, fix $(x,y) \in L^\infty(T,Y) \times L^1 (T,Z).$ Assume
		\begin{enumerate}[(i)]
			\item $f(t,u,v) : T \times Y \times Z \to \RR \cup \{+\infty\}$ is normal integrand;
			
			\item there exists $\rho>0$ and a summable function $L : T \to [0,+\infty)$ such that
			$$
			f(t,u,v) \leq f(t,u',v) +L(t) \norm{u - u'}, \hspace{0.2cm} \forall u,u' \in x(t) + \rho \clBB_{Y}, v \in Z, \, \text{a.e.} \, t;
			$$
			
			\item 
			$G(x,y):=\int_{T} f(t,x(t),y(t)) \dd \mu(t)$ is proper
			 lower semicontinuous at $(x,y)$ with $G(x,y) \in \RR.$
		\end{enumerate}
		Then $\partial_{(x,y)}^{\uparrow} G(x,y) \subset S_{\text{reg}}(x,y),$ where
		\begin{align*} 
			S_{\text{reg}}(x,y)= \left\{(J_1 \xi, \eta ) : 
			\begin{array}{l}
				(\xi,\eta) \in L^1(T,Y^{*}) \times L^\infty(T,Z^{*}), \norm{\xi(t)} \leq L(t) \, \text{a.e.} \\
				(\xi(t), \eta(t)) \in \partial_{(u,v)}^{\uparrow} f_t(x(t),y(t)) \, \text{a.e.}
			\end{array}
			\right\}.
		\end{align*}
		Equality holds if $\partial^{\uparrow} G(x,y) \neq \emptyset$ and for some \textbf{measurable} $m : T \to [0,+\infty)$ it holds $f(t,u,v) \leq f(t,u,v')+ m(t) \norm{v-v'}$ for all $u \in x(t) + \rho \clBB_{Y}, \, v,v' \in Z$ and a.e. $t \in T.$
	\end{theorem}
	\begin{proof}
		(I.)
		Fix $(x,y) \in L^\infty(T,Y) \times L^1(T,Z)$ as in the premises of the theorem. We identify the spaces $L^1(T,Z) \times L^1(T,\RR)$ and $L^1(T, Z \times \RR)$ in the natural way. Put $X_0:=L^\infty(T,Y) \times L^1(T,Z)$ and 
		$$
		C:=\{(z,r) \in X_0 \times L^1(T,\RR) : r(t) \geq f_t(z(t)) \, \text{a.e.}\}, \hspace{0.2cm} H(z):=\inf_{(z,r) \in C} \int_T r \dd \mu.
		$$
		Then $C$ is closed and decomposable. By lower semicontinutity of $G$ at $(x,y)$ and decomposability of $C,$ there exists an open neightbourhood $W$ of $(x,y)$ in $X_0$ such that $G=H$ on $W.$
		Indeed, put $z_0:=(x,y)$ and write $f_{z}(t):=f_t(z(t))$ for $z \in X_0.$ By lower semicontinuity at $z_0$ choose an open neightbourhood $W$ of $z_0$ such that $G \geq G(z_0)-1$ on $W.$ Suppose $G(z) \neq H(z)$ for some $z \in W.$ If $G(z)$ were finite, then $f_z$ would be summable and would itself attain the infimum defining $H(z),$ giving $G(z)=H(z).$ Thus neccesarily $G(z)=+\infty$ and $H(z)< +\infty.$ The latter gives a summable majorant $r$ of $f_z.$ so $f_{z}^{+} \leq r^{+}.$ Since $G(z)=+\infty,$ it follows that $\int_{T} f_{z}^{-} \dd \mu = \infty.$ By $\sigma$-finiteness, choose a finite-measure set $B \subset \{f_z < 0\}$ on which $f_z$ is bounded and $\int_{B} f_z \dd \mu < G(z_0) -1 - \norm{f_{z_0}}_{L^1}.$ This last ask is possible since $\int_{T} f_{z}^{-} \dd \mu = \infty$ and so the integral of $f_z$ can be made as negative as we wish. Put $z_B := \ind_B z + \ind_{T \setminus B}z_0.$ Since $\norm{z_B -z_0} \leq \norm{z- z_0},$ we have $z_B \in W.$ The integrand $f_{z_B}$ is summable, and therefore
		$$
		G(z_0)-1 \leq G(z_{B}) = \int_B f_z \dd \mu + \int_{T \setminus B}f_{z_0} \dd \mu \leq \int_B f_{z}\dd \mu + \norm{f_{z_0}}_{L^1} < G(z_0)-1.
		$$
		A contradiction proving $G=H$ on $W.$
		Consequently $H$ is lower semicontinuous at $(x,y).$
		Put $\varphi(t):=f_t(x(t),y(t)).$ Since $G(x,y)$ is finite, $\varphi$ is summable. Therefore $(x,y,\varphi) \in C$ and the infimum defining $H(x,y)$ is attained at $r=\varphi.$
		
		Put $X:=L^\infty(T,Y) \times L^1(T,Z\times \RR), \, e:=(x,(y,\varphi)) \in X$ and the bounded linear operator
		$
		A : X \to X_0 \times \RR, \, A(u,v,r):=\left(u,v,\int_T r \dd \mu \right).
		$
		The argument of Giner \cite[Proposition~3.2]{Giner1998} on $W,$ where $G=H,$ gives 
		$$
		A[C] \cap (W \times \RR) = \epi G \cap (W \times \RR) \hspace{0.2cm} \text{and} \hspace{0.2cm} \int_T \varphi \dd \mu = G(x,y).
		$$
		Let $F : T \times Y \rightrightarrows Z \times \RR$ be defined as
		$$F(t,u):=\{(v,r) \in Z \times \RR : r \geq f(t,u,v)\}=\epi_{v}f(t,u,\cdot).
		$$
		Then $\Gr F(t,\cdot)=\epi f_t$ and $C=\Sel_{\infty,1}\{t \mapsto \Gr F(t,\cdot)\}.$ Moreover the Lipschitz property of $f(t,\cdot,v)$ makes $F$ integrably Lipschitz in the sense
		\begin{align*}
			F(t,u) \subset F(t,u') + L(t) \norm{u-u'} \clBB_{Z \times \RR}, \, \text{for a.e. $t$ and all $u,u' \in x(t) + \rho \clBB_{Y}.$}
		\end{align*}
		
		If $\partial^{\uparrow}G(x,y)$ is empty, there is nothing to prove. Else, let $(\Xi,\eta) \in \partial^{\uparrow} G(x,y)$ be arbitrary. Then 
		$$(\Xi,\eta, -1) \in \CN_{\epi G}(x,y,G(x,y))=\CN_{A[C]}(A(e))
		$$ 
		and we can apply Lemma \ref{lemma:the-Giner-lemma} (a) and (c) with Banach space $X_{0}$ and decomposable set $C \subset X_0 \times L^1(T,\RR)=X.$ Therefore 
		$$
		A^{*}(\Xi,\eta,-1)=(\Xi,\eta - \ind_{T}) \in \CN_{C}(e).
		$$
		Now we apply Corollary and conclude that 
		\begin{align*}
			(\Xi,\eta, - &\ind_{T}) \in \CN_{C}(e) = \cl{N_{\text{reg}}}^{\sigma(X^{*},X)}, \, \text{where} \\ 
			N_{\text{reg}} &:= \left\{(J_1 a, (b,c)) : 
			\begin{array}{l}
				a \in L^1(T,Y^{*}), (b,c) \in L^\infty(T,Z^{*} \times \RR), \\
				(a(t), (b(t), c(t))) \in \CN_{epi f_t}(x(t),y(t),\varphi(t)) \, \text{a.e.}
			\end{array} \right\}.
		\end{align*}
		That is 
		$
		N_{\text{reg}} = J [ \Sel_{1,\infty}\{t \mapsto \CN_{\Gr F(t,\cdot)}(x(t),y(t),\varphi(t))\}] \subset X^{*},
		$
		 where we've defined $J(a,(b,c)):=(J_1(a), (b,c))$ for all $(a,(b,c))$ as above and 
		 $$
		 J_1 : L^1(T,Y^{*}) \to (L^\infty(T,Y))^{*}, \hspace{0.2cm} \left<J_1 \xi, u\right>=\int_T \left<\xi, u\right>\dd \mu
		 $$
		 is the bidual embedding of $L^1(T,Y^{*}),$ since $Y$ is reflexive. In particular $J_{1}$ is isometry and $L^1(T,Y^{*})$ in its weak topology is homeomorphic to $J_{1}[L^1(T,Y^{*})]$ in the $\text{w}^{*}$-topology in $[L^\infty(T,Y)]^{*}.$ We prove that $N_{\text{reg}}$ is $\text{w}^{*}$-closed in $X^{*}.$
		To this end we employ the fact that $N_{\text{reg}}$ is convex in $X^{*}$ and so by virtue of the Banach-Dieudonn\'e theorem it suffices to prove that $N_{\text{reg}} \cap R \clBB_{X^{*}}$ is $\text{w}^{*}$-closed for arbitrary $R>0.$
		Pick $R>0$ and note that since $J$ is isometry and $Z^{*}\times \RR$ is normed with the maximum norm it holds
		\begin{align*}
			&N_{\text{reg}} \cap R \clBB_{X^{*}} \\
			&=J [ \Sel_{1,\infty}\{t \mapsto \CN_{epi f_t}(x(t),y(t),\varphi(t))\} ] \cap ( R \clBB_{(L^\infty(T,Y))^{*}} \times R \clBB_{L^\infty(T,Z^{*} \times \RR)}) \\
			&=\left\{(J_1 a,(b,c)) :
			\begin{array}{l}
				(a,(b,c)) \in L^1(T,Y^{*}) \times L^\infty(T,Z^{*} \times \RR) \\
				(a(t),(b(t),c(t))) \in \CN_{epi f_t}(x(t),y(t),\varphi(t)) \, \text{a.e.} \\
				\norm{J_1 a}_{(L^\infty)^{*}} \leq R, \, \norm{b(t)} \leq R, \, |c(t)| \leq R \, \text{a.e.} \\
			\end{array} \right\} \\
			&=\left\{(J_1 a ,(b,c)) :
			\begin{array}{l}
				(a,(b,c)) \in L^1(T,Y^{*}) \times L^\infty(T,Z^{*} \times \RR) \\
				(a(t),(b(t),c(t))) \in \CN_{epi f_t}(x(t),y(t),\varphi(t)) \, \text{a.e.} \\
				\norm{a}_{L^1} \leq R, \, \norm{b(t)} \leq R, \, |c(t)| \leq R \, \text{a.e.}
			\end{array} \right\} \\
			&=J\left[\Sel_{1,\infty}\{t \mapsto \CN_{\epi f_t}(x(t),y(t),\varphi(t))\} \cap (R\clBB_{L^1(T,Y^{*})} \times R \clBB_{L^\infty(T,Z^{*}\times \RR)} )\} \right].
		\end{align*}
		
		Denote the set in underneath $J$ in the last line by $D_{R}.$ Equip it with the product of the weak topology on $L^1(T,Y^{*})$ and the $\text{weak}^{*}$ topology on $L^\infty(T,Z^{*} \times \RR).$ From the previous remark $J$ is homeomorphism of $(L^1(T,Y^{*}) \times L^\infty(T,Z^{*} \times \RR), \text{w} \times \text{w}^{*})$ onto  its image 
		$$(J[L^1(T,Y^{*}) \times L^\infty(T,Z^{*} \times \RR)], \sigma(X^{*},X)) \hspace{0.2cm} \text{in $(X^{*},\sigma(X^{*},X)).$}
		$$
		By the equivalence in Theorem we have 
		$$
		D_{R} =J^{-1}\left[ \CN_{C}(e) \cap R \clBB_{X^{*}} \right] = J^{-1} \left[ \cl{N_{\text{reg}}}^{\sigma(X^{*},X)} \cap R \clBB_{X^{*}} \right],
		$$
		and so $D_{R}$ is closed in the considered product topology as it is a continuous preimage of a closed set. We will now prove that $J[D_{R}]=N_{\text{reg}} \cap R \clBB_{X^{*}}$ is compact in $(X^{*}, \sigma(X^{*},X)).$
		For a.e. $t$ and any $u \in Y$ with $\norm{u}_{Y} \leq 1,$ the Lipschitz condition gives $(\pm u, 0, L(t)) \in \CT_{\epi f_t}(x(t),y(t),\varphi(t)).$ Indeed, for arbitrar y $(a,b,s) \in \epi f_t \cap (x(t) +\rho/2 \clBB_{Y}) \times Z \times \RR, \, \tau \in [0,\rho/2]$ it holds
		$$
		f_t(a \pm \tau u, b) \leq f_t(a,b) + \tau L(t) \norm{u}_{Y} \leq s + \tau L(t).
		$$
		Equivalently $(a,b,s) + \tau (\pm u, 0, L(t)) \in \epi f_t.$
		This holds uniformly over the nearby epigraph points $(a,b,s)$ and for arbitrary small $\tau>0,$ from which we conclude $(\pm u, 0, L(t))$ is Clarke tangent to $\epi f_t$ at $(x(t),y(t), \varphi(t))$ for any $\norm{u}_Y$ and a.e. $t \in T.$
		Thus for any $(a,(b,c)) \in D_R$ polarity gives $\pm \left<a(t),u \right> + c(t) L(t) \leq 0$ a.e. and taking supremum over $\norm{u}_{Y} \leq 1$ we obtain that any element $(a,(b,c))$ of $D_R$ satisfies
		\begin{equation} \label{eq:lipschitz-estimate-corollary}
			\norm{a(t)} \leq - c(t) L(t)  \leq R L(t) \, \text{a.e.}
		\end{equation}
		Therefore $D_{R} \subset K_{RL} \times R \clBB_{L^\infty(T,Z^{*} \times \RR)},$ where 
		$$K_{RL}:=\{a \in L^1(T,Y^{*}) : \norm{a(t)} \leq R L(t) \, \text{a.e.}\}.$$
		The common integrable bound yields the weak compactness of $K_{RL}$ in $L^1(T,Y^{*});$ while the second factor is $\text{w}^{*}$-compact by Banach-Alaoglu. Therefore $D_{R}$ is compact in $(L^1(T,Y^{*}) \times L^\infty(T,Z^{*} \times \RR), \text{w} \times \text{w}^{*})$ as it is a closed subset of a compact. Therefore $N_{\text{reg}} \cap R \clBB_{X^{*}}=J[D_{R}]$ is compact in $(X^{*},\sigma(X^{*},X))$ as a continuous image of a compact. In particular $N_{\text{reg}} \cap R \clBB_{X^{*}}$ is $\text{weak}^{*}$ closed in $X^{*}$ and since $R>0$ was arbitrary and $N_{\text{reg}}$ is convex we conclude that $N_{\text{reg}}$ is $\sigma(X^{*},X)$ closed in $X^{*}.$ Therefore the obtained normal $(\Xi,\eta, -\ind_{T}) \in N_{\text{reg}}$ is regular in the sense that $\Xi=J_1 \xi$ for some $\xi \in L^1(T,Y^{*})$ with $(\xi(t),\eta(t),-1) \in \CN_{\epi f_t}(x(t),y(t),\varphi(t))$ a.e. Applying (\ref{eq:lipschitz-estimate-corollary}) for this $(\xi(t),\eta(t),-1)$ guarantees $\norm{\xi(t)}_{Y^{*}} \leq L(t)$ a.e. and finishes the proof of the inclusion.
		
		We devote the rest of the proof to proving the equality claim. 
		
		(II.) \textit{The Lipschitz case.} We'll first prove the equality under the additional assumption that $m \in L^\infty (T,[0,+\infty)).$ Let 
		$$
		O:=(x + \rho \BB_{L^\infty}) \times L^1(T,Z), \, z_0:=(x,y)
		$$ and define $\Phi(u,v)(t):=f(t,u(t),v(t))$ for $(u,v) \in O$ and a.e. $t \in T.$ The Lipschitz estimate and essential boundedness of $m,$ together with $\Phi(z_0)=\varphi,$ yield that $\Phi$ is $L^1(T,\RR)$-valued function on $O$ and 
		\begin{align*}
			\norm{\Phi(u,v)-\Phi(u',v')}_{L^1} \leq \norm{L}_{L^1}\norm{u-u'}+\norm{m}_{L^\infty}&\norm{v-v'}, \\
			&\forall \, (u,v), \, (u',v') \in O.
		\end{align*}
		Consequently $\Phi : O \to L^1(T,\RR)$ is Lipschitz and $G$ is locally Lipschitz at $z_0:=(x,y).$
		$C:=\{(u,v.r) \in X_0 \times L^1(T,\RR): r(t) \geq f(t,u(t),v(t)) \, \text{a.e.}\}$ is decomposable in $X_0 \times L^1(T,\RR)$ and locally (on $O$) represented as the epigraph of the Lipschitz function $\Phi : O \to L^1(T,\RR),$ as in the assumption (i) of Propostion \ref{proposition:the-lipschitz-case}.
		Further by Step I, every $\Theta \in \widehat{\partial}G(z_0)$ admits the representation $\Theta =(J_1 \alpha, \beta),$ for $(\alpha, \beta) \in L^1(T,Y^{*}) \times L^\infty(T,Z^{*}).$ In particular for $B \in \Sigma, \, (u,v) \in X_0$ we have
		$$
		\left<\Theta, \ind_{B}(u,v)\right> = \int_B \left[\left< \alpha(t),u(t)\right> + \left<\beta(t),v(t)\right> \right]\dd \mu,
		$$
		with the summable density $a(t):=\left<\alpha(t),u(t)\right> + \left<\beta(t),v(t)\right>.$ Thus all premises of Proposition \ref{proposition:the-lipschitz-case} are fulfilled for the function equal to $G$ on $O$ and $+\infty$ outside $O.$ Its epigraph agrees with $\epi G$  near $(z_0,G(z_0)).$ Therefore Propostion \ref{proposition:the-lipschitz-case} yields $\epi G \cap (O \times \RR) = A[C] \cap (O \times \RR)$ and
		\begin{equation}\label{eq:inverse-A-tangent-inclusion}
			\CT_{\epi G}(z_0,G(z_0)) =\CT_{A[C]}(z_0,G(z_0)) \subset A \left[ \CT_{C}(z_0,f_0) \right].
		\end{equation}
		Let $\zeta = (J_1 \xi, \eta) \in S_{\text{reg}}(z_0)$ be arbitrary. Then from $(\xi(t),\eta(t),-1)\in \CN_{\epi f_t}(x(t),y(t),f_0(t))$ a.e. and by an argument esbalished in Step I we have $A^{*}(\zeta,-1)=(J_1 \xi, \eta, -\ind_{T}) \in \CN_{C}(z_0,f_0).$
		For any $(w,\alpha) \in \CT_{\epi G}(z_0,G(z_0)),$ inclusion (\ref{eq:inverse-A-tangent-inclusion}) provides $(w,r) \in \CT_{C}(z_0,f_0)$ with $A(w,r)=(w,\alpha)$ yielding
		\begin{align*}
			\left<(\zeta,-1),(w,\alpha)\right>=\left<(\zeta,-1),A(w,r)\right>=\left<A^{*}(\zeta,-1),(w,r)\right> \leq 0,
		\end{align*}
		Therefore by polarity $(\zeta,-1) \in \CN_{\epi G}(z_0,G(z_0)),$ concluding the proof in that special case.
		
		(III.) \textit{The general case.} In general $m : T \to [0,+\infty)$ is solely measurable and finite a.e. Let $\zeta = (J_1 \xi, \eta) \in S_{\text{reg}}(z_0)$ be arbitrary. The assumption $\partial^{\uparrow}G(z_0)  \neq \emptyset$ allows us to choose a fixed reference $\zeta_0 \in \partial^{\uparrow}G(z_0).$ By Step I $\zeta_0=(J_1 \xi_0, \eta_0)$ for some $(\xi_0,\eta_0) \in L^1(T,Y^{*})\times L^\infty(T,Z^{*})$ as there. 
		
		The integral functional $G$ is assumed to be finite and lower semicontinuous at $z_0$ and proper in the sense that it does not attain value $-\infty.$ That is $G: X_0 \to \RR \cup \{+\infty\}.$ Then it trivially decomposes as (\ref{eq:decomposition-of-G}) in Lemma \ref{lemma:the-pasting-lemma}  on a neightbourhood of $z_0.$ Indeed for arbitrary $E \in \Sigma, \, z \in W$ splitting the integral gives
		$$
		G(z)=G_{E}(\ind_{E}z) + G_{T \setminus E}(\ind_{T \setminus E}z), \hspace{0.2cm} \text{where $G_E(\ind_{E}z)=\int_{E}f(t,z(t)) \dd \mu.$}
		$$
		For the lower semicontinuity of $G_E$ at $P_E z_0,$ use the identity
		$$
		G_E(w)=G(w+ P_{T \setminus E}z_0) - \int_{T \setminus E} \varphi \dd \mu, \, \, \, w \in X_E.
		$$
		This also gives finiteness there, and the same argument applies on $T \setminus E.$
		For each $n \in \NN$ denote $E_{n}:=\{t \in T : m(t) \leq n\}.$ Then $E_{n} \uparrow T$ a.e., that is $\ind_{T \setminus E_n}(t) \searrow 0$ a.e. Step II is applicable on each restricted space $X_{E_n}:=P_{E_n}[X_0],$ naturally identified with $L^\infty(E_n,Y)\times L^1(E_n,Z).$ Indeed there the modulus $m$ is bounded and therefore we obtain $\zeta_{|X_{E_n}} \in \partial^{\uparrow} G_{E_n}(P_{E_n}z_0)$ for each $n \in \NN.$
		The restriction conclusion is immediate if $E_n$ is null.
		Successive application of Lemma \ref{lemma:the-pasting-lemma} (c) with reference $\zeta_0$ produces 
		$$
		\zeta_n :=P_{E_{n}}^{*}\zeta + P_{T \setminus E_n}^{*}\zeta_0 \in \partial^{\uparrow}G(z_0), \hspace{0.2cm} \forall n \in \NN.
		$$
		That is $\zeta_n=(J_1(\ind_{E_n}\xi + \ind_{T \setminus E_n}\xi_0 ), \ind_{E_n}\eta + \ind_{T \setminus E_n}\eta_0).$ We claim that 
		$$
		\zeta_n \overset{\sigma(X_{0}^{*},X_{0})}{\longrightarrow} \zeta,
		$$
		which combined with the $\text{weak}^{*}$-closedness of $\partial^{\uparrow}G(z_0)$ and $\zeta_n \in \partial^{\uparrow}G(z_0)$ proves $\zeta \in \partial^{\uparrow}G(z_0)$ and the desired inclusion follows.
		Indeed for any $(u,v) \in X_0$ the estimate
		\begin{align*} \label{eq:estimate-for-weak-star-convergence}
			|\left<\zeta_n - \zeta , (u,v)\right>| \leq 2\norm{u}_{L^\infty}\int_{T \setminus E_n} L \dd \mu + (\norm{\eta_0}_{L^\infty} + \norm{\eta}_{L^\infty})\int_{T \setminus E_n} \norm{v(t)} \dd \mu,
		\end{align*}
		the fact $\ind_{T \setminus E_n}(t) \searrow 0$ a.e. and the summability of $L(\cdot), \, \norm{v(\cdot)}$ yields the convergence to zero of the right handside in the above estimate, proving the $\text{weak}^{*}$-convergence of the sequence of subgradients and finishing the proof.
		\end{proof}
		The support functiona of a closed subset $C$ of a Banach space is denoted by $\sigma_{C}(x)=\sup_{y \in C}\left<x,y\right>;$ the indicator function of $C$ denoted by $\iota_{C}(y)$ is $0$ if $y \in C$ and $+\infty$ else. If $f : X \to \RR \cup\{+\infty\}$ is proper lower semicontinuous at $x \in \dom f$ and $v \in X,$ we denote its (Clarke-Rockafellar) generalized directional gradient $f^{\uparrow}(x;u):=\sigma_{\partial^{\uparrow}f(x)}(u).$ If $f$ is locally Lispchtiz at $x,$ then this generalized gradient reduces to the Clarke's directional gradient, which we emphasized by denoting $f^{\circ}(x;v).$
		\begin{corollary}
			Let $(T,\Sigma,\mu)$ be a complete $\sigma$-finite measure space, let $Y,Z$ be separable reflexive Banach spaces, fix $(x,y) \in L^\infty(T,Y) \times L^1 (T,Z).$ Assume
			\begin{enumerate}[(i)]
				\item $f(t,u,v) : T \times Y \times Z \to \RR \cup \{+\infty\}$ is normal integrand;
				
				\item there exists $\rho>0,$ a summable $L : T \to [0,+\infty)$ and a measurable $m : T \to [0,\infty),$ such that for a.e. $t \in T$ and every $v, v' \in Z$
				$$
				f(t,u,v) \leq f(t,u',v') +L(t) \norm{u - u'} + m(t) \norm{v-v'}, \hspace{0.2cm} 
				\forall u,u' \in x(t) + \rho \clBB_{Y}.
				$$
				
				\item $G(x,y):=\int_{T}f(t,x(t),y(t))\dd \mu$ is proper and lower semicontinuous at $(x,y)$ with $G(x,y) \in \RR.$
				
				\item $\partial^{\uparrow}G(x,y) \neq \emptyset.$
			\end{enumerate}
			
				Then for any $(u,v) \in L^\infty(T,Y) \times L^1(T,Z)$
				$$
				G^{\uparrow}((x,y),(u,v)) = \int_{T} f_{t}^{\circ}((x(t),y(t)), (u(t),v(t)))\dd \mu;
				$$
				\begin{proof}
					Set $C(t):=\widehat{\partial}f_t(x(t),y(t)).$ By Theorem
					\ref{theorem:infty-one-theorem}
					$$
					\partial^{\uparrow}G(x,y) = S_{\text{reg}}(x,y)= \{(J_1 \xi ,\eta) : (\xi, \eta) \in \Sel_{1,\infty}(C)\}.
					$$
					We refer to the theory of convex integral functionals, developed by Rockafellar, applied to the indicator integrands. For example, Theorem 2 in \cite{Rockafellar1971}, applied to the decomposable spaces $V:=L^1(T,Y^{*}) \times L^{\infty}(T,Z^{*})$ and $X:=L^\infty(T,Y) \times L^1(T,Z)$ and the convex normal integrand $h(t,p):=\iota_{C(t)}(p).$ Note that $t \mapsto C(t)$ has measurable graph and nonempty closed convex values. Its integral functional on $V$ is $I_h =\iota_{\Sel_{1,\infty}(C)}.$ The existence of a selection $(\xi_0,\eta_0) \in \Sel_{1,\infty}(C)$ gives a point at which the integral is finite $I_{h}(\xi_0,\eta_0)=0<\infty.$ Finally, $Y^{*}, Z^{*}$ are reflexive and so the aforementioned result yields
					$$
					\sigma_{\Sel_{1,\infty}(C)}(u,v)=(I_{h})^{*}(u,v)=\int_{T} h_{t}^{*}(u(t),v(t))\dd \mu = \int_{T} \sigma_{C(t)}(u(t),v(t))\dd \mu.
					$$
					The last integral above is well defined. Indeed, since $(\xi_0(t),\eta_0(t)) \in C(t)$ a.e. yields $\sigma_{C(t)(u(t),v(t))} \geq \left<x_0(t),u(t)\right> + \left<\eta_0(t), v(t)\right>$ a.e. yielding that the negative part of $\sigma_{C(t)}(u(t),v(t))$ is integrable. 
					Additionally the canonical bidual embedding 
					$$J_1 : L^1(T,Y^{*}) \to [L^\infty(T,Y)]^{*}, \, \left<J_1 \xi, u\right> =\int_T \left<\xi, u\right> \dd \mu$$ preserves the integral pairing so
					\begin{align*}
					\sigma_{S_{\text{reg}}(x,y)}(u,v)&=\sup_{(\xi,\eta) \in \Sel_{1,\infty}(C)}\left(\left< J_1 \xi , u\right>  + \left< \eta, v\right> \right) \\
					&=\sup_{(\xi,\eta) \in \Sel_{1,\infty}(C)} \int_{T} \left( \left<\xi,u\right> + \left<\eta,v\right> \right) \dd \mu \\
					&=\sigma_{\Sel_{1,\infty}(C)}(u,v),
					\end{align*}
					where the last support functional is taken with respect to the integral pairing and not the whole dual pairing. The conjugates and support functions in Rockafelllar's Theorem 2 are also taken with respect to the integral pairing between $V$ and $X.$
					
					Armed with these two facts, the claim follows
					\begin{align*}
						G^{\uparrow}((x,y),(u,v)) =\sigma_{\partial^{\uparrow}G(x,y)}(u,v)&=\sigma_{S_{\text{reg}}(x,y)}(u,v) \\
						&=\sigma_{\Sel_{1,\infty}(C)}(u,v) \\
						&=\int_{T} \sigma_{C(t)}(u(t),v(t))\dd \mu \\
						&=\int_{T} f_{t}^{\circ}((x(t),y(t)),(u(t),v(t)) \dd \mu.
					\end{align*}
				\end{proof}
		\end{corollary}
		
		\section{Integral functionals on $L^p \times L^r, \, p, r \in [1,\infty)$}
		
		Fix a point $z_0 \in L^p(T,Y)\times L^r(T,Z).$ Let $D_{R}(t):=\{w \in Y\times Z : \norm{w_i - z_{0,i}(t)} \leq R, \, i=1,2\}$ and let 
		$$
		D_E:=\{v \in X_E : v(t) \in D_{R/2}(t) \, \text{a.e. on $E$}\}.
		$$
		and endow it with the sum norm $\norm{v}:=\norm{v_1}_{L^{p}} + \norm{v_2}_{L^{r}}.$
		
		\begin{lemma} \label{lemma:combinatorial-argument}
			Let $(T, \Sigma, \mu)$ be a complete $\sigma$-finite measure space, let $Y,Z$ be Banach spaces, let $p,r \in [1,\infty)$ and fix $z_0 \in L^p(T,Y) \times L^r(T,Z).$ Let $G=I_f$ and $F=I_g$ be proper integral functionals of normal integrands. Assume
			\begin{enumerate}[(i)]
				\item $G$ is lower semicontinuous and finite at $z_0;$
				
				\item $F$ is continous and finite at $z_0;$
				
				\item there exists $R>0$ such that $f_t(w)=g_t(w)$ for a.e. $t \in T$ and every $w \in D_{R}(t):=\{w \in Y \times Z : \norm{w_i - z_{0,i}(t)} \leq R, \, i=1,2\};$
				
			\end{enumerate}
			Then for every $\gamma>0,$ there exists a measurable $E \subset T$ and constants $K, \rho >0$ with $\mu(T \setminus E) \leq \gamma$ such that
			for every $y \in \dom G_E$ with $\norm{y-z_{E}} < \rho,$ it holds
				$$
				F_E(y) - G_E(y) \leq K d(y, D_{E}).
				$$
		\end{lemma}
		\begin{proof} Denote $Y_1:=Y, \, Y_2 :=Z, \, q_1:=p$ and $q_2:=r.$
		If $w \in Y_1 \times Y_2$ let
		$$
		J_t(w):=\sum_{i=1}^2 \left( \frac{2 \operatorname{dist}(w_i,z_{0,i}(t)+\frac{R}{2}\clBB_{Y_i})}{R} \right)^{q_i}.
		$$
		For $w \in L^{q_1}(T,Y_1) \times L^{q_2}(T,Y_2)$ put $J(w):=\int_T J_t(w(t)) \dd \mu.$
		Then $J_t(w) \geq 1$ and $\norm{w_i - z_{0,i}(t)}^{q_i} \leq R^{q_i}J_t(w), \, i=1,2$ whenever $w \notin D_{R}(t).$
		If $v=z_0$ a.e. on $\{t : v(t) \in D_R(t)\},$ then 
		$$
		\norm{v- z_0}_{L^{q_1}\times L^{q_2}} \leq R \sum_{i=1}^{2} J(v)^{1/q_i}.
		$$
		Since $F-G$ is upper semicontinuous at $z_0,$ and zero there, for all sufficiently larger $m$
		\begin{equation} \label{eq:first-localization-lemma}
			v \in \dom G, \, J(v) \leq \frac{2}{m}, \, v=z_0 \, \text{a.e. on} \, \{t:v(t) \in D_R(t)\} \Rightarrow F(v) - G(v) < 1.
		\end{equation}
		Indeed, these conditions guarantee 
		$$
		\norm{v-z_0}_{q_1,q_2} \leq R \sum_{i=1}^{2}\left(\frac{2}{m}\right)^{1/q_i},
		$$
		which is smaller than any prescribed neightbourhood of $z_0$ in $L^{q_1} \times L^{q_2}$ if $m$ is sufficiently larger. Fix one such $m \in \NN$ with $\frac{1}{m} \leq \gamma.$ We say that $w$ is admissible if $w \in \dom G$ and $J(w) \leq \frac{1}{m}.$ For admissible $w$ put
		$$
		B(w):=\{t : g_t(w(t)) - f_t(w(t)) > m J_t(w(t))\}.
		$$
		Clearly for any such $w$ we have $w(t) \notin D_R(t)$ on $B(w),$ hence $J_t(w(t)) \geq 1$ a.e. on $B(w).$ If $w_1,\ldots,w_N$ is a finite admissible collection and we set
		$$
		D_j:=B(w_j) \setminus \cup_{l < j} B(w_l), \hspace{0.2cm} \alpha_j :=\int_{D_j} J_t(w_j(t)) \dd \mu \leq \frac{1}{m},
		$$
		then neccesarilly $\sum_{j=1}^{N} \alpha_j < \frac{1}{m}.$ To see this assume to the contrary $\sum_{j=1}^{N} \alpha_j \geq \frac{1}{m}$ and let $s$ be the first index with $\sum_{j\leq s}\alpha_j \geq \frac{1}{m}.$ Then
		$$
		\frac{1}{m} \leq \sum_{j \leq s}\alpha_j = \alpha_s  + \sum_{j < s} \alpha_j < \frac{1}{m}+\frac{1}{m}.
		$$
		Construct
		$$ 
		v:=\ind_{T \setminus \cup_{j \leq s}D_j} z_0 + \sum_{j \leq s} \ind_{D_j} w_j.
		$$
		Then $v \in \dom G$ and $v=z_0$ a.e. on $\{t : v(t) \in D_R(t)\}.$ Indeded, on each $D_j$ we have $v(t)=w_j(t) \notin D_R(t),$ and outside $\cup_{j \leq s} D_j$ it holds $v=z_0.$ Also $J(v)=\sum_{j \leq s}\alpha_j < \frac{2}{m}.$ So the constructed $v$ satisfies the premises in (\ref{eq:first-localization-lemma}). This is contradiction in view of the estimate
		\begin{align*}
			F(v) - G(v) &= \sum_{j \leq s} \int_{D_j}[ g_t(w_j(t)) - f_t (w_j(t))] \dd \mu \\
			&> m \sum_{j \leq s}\alpha_j \geq 1.
		\end{align*}
		The obtained contradiction shows that for any finite admisible collection $w_1,\ldots,w_N$ we have $\sum_{j=1}^{N} \alpha_j < \frac{1}{m},$ and thus
		$$
		\mu(\cup_{j=1}^{N} B(w_j)) = \sum_{j=1}^{N} \mu(D_j) \leq \sum_{j=1}^{N} \alpha_j < \frac{1}{m}.
		$$
		Let $\beta_m:=\sup\{\mu(\cup_{j \leq N}B(w_j)) : w_1,\ldots,w_N \, \text{admissible,} \, N \in \NN\}.$ Choose increasing sequence of such finite unions $U_n$ with $\mu(U_n) > \beta_m - \frac{1}{n}$ and put $B_m:=\cup_{n=1}^{\infty}U_n.$ Then $\mu(B_m) = \beta_m \leq \frac{1}{m}$ and for any admissible $w$ $\mu(B(w) \setminus B_m) =0.$ Indeed, $\mu(U_n \cup B(w)) \leq \beta_m$ for every $n,$ so 
		$$
		\mu(B_m \cup B(w)) \leq \beta_m=\mu(B_m).
		$$
		Then $E:=T \setminus B_m$ is constructed so that
		\begin{equation} \label{eq:not-agreement-2}
			g_t(w(t)) - f_t(w(t)) \leq m J_t(w(t)) \hspace{0.2cm} \text{a.e. on $E$}, \hspace{0.2cm} \text{for every admissible $w.$}
		\end{equation} 
		To conclude (a) restrict to the space $X_{E}=L^{q_1}(E,Y_1) \times L^{q_2}(E,Y_2)$ and let $G_E, F_E$ be integrals restricted on $E.$ There $G_E$ is proper lower semicontinuous at $z_{E}:=P_{E}z_0$ with finite value there and $F_E$ is finite in a neightbourhood of $z_E$ and continuous at $z_E.$ Moreover $F_E = G_E$ on $D_{E}:=\{v \in X_{E} : v(t) \in D_{R/2}(t) \, \text{a.e. on $E$}\}.$ Put $C_{R}:=\max\{\left( \frac{2}{R}\right)^{q_i} : i=1,2\}$ and choose $\rho \in (0,\frac{1}{2})$ so small that $C_R(\rho^{q_1} + \rho^{q_2}) \leq \frac{1}{m}$and $F_E$ is finite on $\{y \in X_E : \norm{y - z_E}<\rho\}.$ If $y \in \dom G_E$ with $\norm{y-z_{E}} < \rho,$ then $w:=y+P_{T \setminus E}z_0 \in \dom G$ and 
		$$
		J(w) =\int_{E} J_t(y(t)) \dd \mu \leq \sum_{i=1}^{2} \left(\frac{2}{R} \right)^{q_i} \norm{y_i - z_{E,i}}_{q_i}^{q_i} \leq \frac{1}{m}.
		$$
		Integrating (\ref{eq:not-agreement-2})
		\begin{equation} \label{eq:pre-distance-estimate}
			F_E(y) - G_E(y) \leq m \int_{E}J_t(y(t)) \dd \mu.
		\end{equation}
		For every $v \in D_{E}$ with $\norm{y-v} \leq 1$ it holds 
		$$
		\int_E J_t(y(t)) \dd \mu \leq \sum_{i=1}^{2} \left( \frac{2}{R}\right)^{q_i} \norm{y_i - v_i}_{q_i}^{q_i} \leq C_R \norm{y-v}.
		$$
		But $z_E \in D_E$ and $\norm{y-z_{E}} < \frac{1}{2},$ taking the infimum over such $v$ gives us
		$$
		F_{E}(y)-G_{E}(y) \leq m C_{R} \operatorname{dist}(y,D_{E}),
		$$
		which finishes the proof of (a).
		\end{proof}
		
		\begin{proposition} \label{proposition:tangent-comparison}
			Let $(T,\Sigma,\mu)$ be a complete $\sigma$-finite measure space, let $Y,Z$ be Banach spaces, let $p,r \in [1,\infty).$ Let $G=I_f$ and $F=I_g$ be proper integral functionals of normal integrands, fix $z_0 \in L^p(T,Y) \times L^r(T,Z).$ Assume
			\begin{enumerate}[(i)]
			\item $G$ is lower semicontinuous at $z_0$ with finite value there and $F$ is globally Lipschitz with finite values;
			
			\item there exists $R>0$ such that $f_t(w)=g_t(w)$ for a.e. $t$ and all $w \in D_R (t):=\{w \in Y \times Z : \norm{w_i - z_{0,i}(t)} \leq R, \, i=1,2\};$ 
			
			\item $\partial^{\uparrow}G(z_0) \neq \emptyset.$ 
			\end{enumerate}
			Then  $\partial^{\uparrow}F(z_0) \subset \partial^{\uparrow} G(z_0).$
		\end{proposition}
		\begin{proof}
			Put $c:=F(z_0)=G(z_0).$
			To prove that $\partial^{\uparrow}F(z_0) \subset \partial^{\uparrow} G(z_0)$ it suffices to show $\CT_{\epi G}(z_0,c) \subset \CT_{\epi F}(z_0,c).$ Put $L:=\operatorname{Lip}(F).$ Let $E$ be supplied by Lemma \ref{lemma:combinatorial-argument} (a) and keep $D_{E}, K$ and $\rho$ from there. We'll first prove $\CT_{\epi G_{E}}(z_{E},c_E) \subset \CT_{\epi F_E}(z_E,c_E),$ where $F_E,\, G_E$ are the integrals over $E, \, z_{E}:=P_{E}z_0$ and $c_E=F_E(z_E)=G_E(z_E).$ The extension $x \mapsto + P_{T \setminus E} z_0$ gives $\operatorname{Lip}(F_E)\leq L.$ Fix $(h,s) \in \CT_{\epi G_E}(z_E, c_E)$ and $\varepsilon>0.$ Let $\eta>0$ be such that
			\begin{equation} \label{eq:choosing-eta-2}
				(1+ 3L + 2 K) \eta < \varepsilon.
			\end{equation}
			By the definition of the Clarke tangent cone, there exist $\delta_G, \lambda_G >0$ such that whenever $(u,\alpha) \in \epi G_E$ satisfy $\norm{(u,\alpha)-(z_E,c_E)} < \delta_G$ and $\tau \in (0,\lambda_G),$ there is $y \in \dom G_E$ with
			\begin{equation} \label{eq:tangency-3}
				\norm{y - (u + \tau h)} \leq \eta \tau, \hspace{0.2cm} G_E(y) \leq \alpha + \tau (s + \eta).
			\end{equation}
			Let $\alpha >0$ be such that $\mu(A) < \alpha$ implies $\norm{P_A h} \leq \eta.$ Let $a>0$ with $2 \sum_{i=1}^2 (\frac{2a}{R})^{q_i} < \alpha.$ Choose $\delta, \lambda>0$ with
			\begin{equation} \label{eq:choice-of-delta-lambda-4}
				 \delta < \min\left\{ \frac{a}{2}, \frac{\rho}{2}, \frac{\delta_G}{1+L}\right\}, \hspace{0.2cm} \lambda < \min\left\{ \lambda_G, \frac{a}{2(1+\norm{h})}, \frac{\rho}{2(1+\norm{h}+\eta)}\right\}.
			\end{equation}
			Let $x \in X_E \cap (z_E + \delta \BB_{L^p \times L^r})$ and $\tau \in (0,\lambda)$ be arbitrary and define
			$$
			S:=\{t \in E : x(t) \notin D_{R/2}(t) \, \, \text{or} \, \, (x+\tau h)(t) \notin D_{R/2}(t)\}.
			$$
			Put $b:=P_{E \setminus S}x + P_{S}z_E$ and $w:=P_{E \setminus S}(x+ \tau h) + P_{S}z_E = b+  \tau P_{E \setminus S}h.$ Then $b,w \in D_{E}$ and $\norm{b-z_{E}}_{L^p \times L^r} \leq \norm{x - z_{E}}_{L^p \times L^r}.$ By (\ref{eq:choice-of-delta-lambda-4}) both $x$ and $x+\tau h$ are within $a$ of $z_E$ in $X_{E}.$ 
			
			Chebyshev's inequality gives
			$$
			\mu(S) \leq \sum_{i=1}^2 \left( \frac{2}{R} \right)^{q_i}\left( \norm{x_i - z_{E,i}}_{L^{q_i}}^{q_i} + \norm{(x_i + \tau h_i) - z_{E,i}}_{L^{q_i}}^{q_i}\right) < \alpha.
			$$
			In particular $\norm{P_S h}_{L^p \times L^r} \leq \eta.$ Splitting the integral over $E \setminus S$ and $S,$ and using $x+\tau h = w$ and $x=b$ on $E \setminus S$ yields
			\begin{align}
				F_E(&x+ \tau h) - F_{E}(x)  \nonumber \\
				&= 
				\int_{E \setminus S}[g_t(x + \tau h)-g_t(x)]\dd \mu + \int_{S}[g_t(x+\tau h)-g_t(x)] \dd \mu  \nonumber \\
				&=\int_{E \setminus S}[g_t(w) -g_t(x)]\dd \mu + \int_{S}[g_t(x+\tau P_S h) -g_t(x)] \dd \mu \nonumber \\
				&=[F_E(w)-F_E(b)] +[F_E(x+ \tau P_S h)- F_E(x)], \label{line:5}
			\end{align}
			where in the last equality we were able to extend the integrals on the whole $E,$ because $\int_S[g_t(w) - g_t(b)] \dd \mu = 0 =\int_{E \setminus S}[g_t(x+ \tau P_S h) - g_t(x)] \dd \mu$ since $w=b(=z_E)$ on $S$ and $x+ \tau P_S h = x$ on $E \setminus S.$  As in Proposition \ref{proposition:the-lipschitz-case}, if $P_S h \neq 0,$ since $F_E$ is Lipschitz in a neighbourhood of the segment $[x,x+ \tau P_S h]$ in $X_E,$ there exist $\beta \in (0,1)$ and $\xi \in \partial^{\uparrow}F_E(x + \beta \tau P_S h)$ such that
			$$
			F_E(x + \tau P_S h) - F_E(x)= \tau \left< \xi, P_S h \right>.
			$$
			Therefore $|F_E(x+ \tau P_S h)-F_E(x)| \leq \tau \norm{\xi}. \norm{P_S h} \leq L \eta \tau.$ If $P_s h =0,$ the same estimate holds trivially.
			In view of (\ref{line:5}), we estimate $F_E(w)-F_E(w)=F_E(w)-G_E(w), \,(b \in D_E).$ 
			
			From $b \in D_E, \, G_E(b)=F_E(b)$ and $\norm{b-z_E}+|G_E(b)-c_E| \leq (1+L)\norm{b-z_E} < \delta_G.$ Thus (\ref{eq:tangency-3}) applies at $(b,G_E(b)),$ and the resulting point $y$ it supplies has $\norm{y-z_E}<\rho$ by (\ref{eq:choice-of-delta-lambda-4}). Also
			$$
			\operatorname{dist}(y,D_E)\leq \norm{y-w} \leq \norm{y - (b+\tau h)} + \tau \norm{P_S h} \leq 2 \eta \tau.
			$$
			This allows us to use the Lipschitz continuity of $F_E,$ the estimate $F_E(y) \leq G_E(y)+K \operatorname{dist}(y,D_E)$ from Lemma \ref{lemma:combinatorial-argument} (a) and  the distance bounds above and estimate
			\begin{align*}
				F_E(w) &\leq F_E(y) + L \norm{w-y} \\ 
				&\leq G_E(y) + K\operatorname{dist}(y,D_E) + L \norm{w-y} \\
				&\leq G_E(y) + 2(K+L)\eta \tau \\
				&\leq G_E(b) + \tau (s + \eta) + 2(K+L)\eta \tau.
			\end{align*}
			Reminding that $G_E(b)=F_E(b),$ since $b \in D_E$ we conclude
			$$
			F_E(w) - F_E(b) \leq \tau [ s + (1+2K + 2L)\eta].
			$$
			Substitute this in (\ref{line:5}) and using the choice (\ref{eq:choosing-eta-2}) of $\eta$ we estimate the whole difference
			\begin{align*}
				F_E(x+ \tau h) - F_E(x) &\leq \tau [s+ (1+2K+2L)\eta] + L\eta \tau \\
				&= \tau[s+(1+2K+3L)\eta] < \tau(s+ \varepsilon).
			\end{align*}
			Thus for every $(x,\sigma) \in \epi F_E$ within $\delta$ of $(z_E,c_E)$ and every $\tau \in (0,\lambda),$ we showed $(x,\sigma) + \tau ( (h,s) + (0,\varepsilon)) \in \epi F_E,$ which witnesses that
			\begin{align*}
			 \epi F_E \cap [ (x,\sigma) &+ \tau ( (h,s) + \varepsilon \clBB_{X_{E} \times \RR} )] \neq \emptyset, \\
			 &\forall (x,\sigma) \in \epi F_E \cap ((z_E,c_E) + \delta \BB_{X_E \times \RR}), \, \forall \tau \in(0,\lambda).
			\end{align*}
			Therefore $(h,s) \in \CT_{\epi F_E}(z_E,c_E)$ hence the restricted inclusion is proven. By polarity \begin{equation} \label{eq:restricted-tangent-comparion-for-subdifferentials}
			\partial^{\uparrow}F_E(z_E) \subset \partial^{\uparrow}G_E(z_E).
			\end{equation}
			
			To conclude the proof, note that so far we haven't used the assumption $\partial^{\uparrow}G(z_0) \neq \emptyset.$ Fix $\zeta \in \partial^{\uparrow}F(z_0),  \, \zeta_0 \in \partial^{\uparrow}G(z_0), \, (h,s) \in \CT_{\epi G}(z_0,G(z_0))$ and  $\varepsilon>0.$ Choose $\gamma>0$ so that $\mu(A) \leq \gamma$ implies $\norm{\zeta - \zeta_0} \norm{P_A h} \leq \varepsilon.$ For any measurable $E$ supplied by Lemma \ref{lemma:combinatorial-argument} (a) with this $\gamma,$ Lemma \ref{lemma:the-pasting-lemma} (a) gives $\zeta_{|X_E} \in \partial^{\uparrow}F_E(z_E).$ By (\ref{eq:restricted-tangent-comparion-for-subdifferentials}) and the pasting formula in Lemma \ref{lemma:the-pasting-lemma} (c)
			$$
			\Theta_E := P_{E}^{*}\zeta+P_{T \setminus E}^{*}\zeta_0=\zeta_{|X_{E}} + \zeta_{0|X_{T \setminus E}} \in \partial^{\uparrow}G(z_0).
			$$
			Thus $\left<(\Theta_E,-1),(h,s)\right> = \left<\Theta_E,h\right> - s \leq 0$ and 
			$$
			|\left<\zeta - \zeta_0, P_{T \setminus E} h \right>| \leq \norm{\zeta - \zeta_0} \norm{P_{T \setminus E}h} \leq \varepsilon.
			$$
			Therefore
			$
			\left< \zeta, h\right> = \left<\Theta_E, h\right> + \left< \zeta - \zeta_0, P_{T \setminus E}h\right> \leq s + \varepsilon
			$
			and since $\varepsilon>0$ was arbitrary, we conclude $\left<(\zeta,-1),(h,s)\right> \leq 0,$ which gives $\zeta \in \partial^{\uparrow}G(z_0)$ and proves $\partial^{\uparrow}F(z_0) \subset \partial^{\uparrow}G(z_0).$
			
			Note that the reverse inclusion holds with a similar, but slightly easier, proof and so equality holds $\partial^{\uparrow}F(z_0) = \partial^{\uparrow}G(z_0).$
		\end{proof}
		
		If $1 \leq p < \infty,$ its conjugate exponent is denoted with $p'$. Then $1' = \infty.$ The assumption on the integrand of the theorem below is equivalent to the assumption that $f_t$ is locally Lipschitz at $(x(t),y(t))$ for a.e. $t \in T.$
		\begin{theorem}
			Let $(T,\Sigma,\mu)$ be a complete $\sigma$-finite measure space, let $Y,Z$ be separable reflexive Banach spaces, let $p,r \in [1,\infty)$ and fix $z_0:=(x,y) \in L^p(T,Y) \times L^r(T,Z).$
			Assume
			\begin{enumerate}[(i)]
				\item $f : T \times Y \times Z \to \RR \cup \{+\infty\}$ is a normal integrand; 
				
				\item there exists measurable functions $K : T \to [0,\infty), \, \rho : T \to (0,\infty)$ such that for a.e. $t \in T$
				\begin{align*}
				f(t,u,v) \leq f(t,u',v')& + K(t)( \norm{u-u'} + \norm{v- v'}), \\
			 	&\forall (u,v), (u',v') \in (x(t),y(t)) + \rho(t) \clBB_{Y \times Z}
				\end{align*}
				\item $G(x,y)=\int_T f(t,x(t),y(t)) \dd \mu$ is proper lower semicontinuous at $(x,y)$ with $G(x,y) \in \RR.$
			\end{enumerate}
			Then $\partial^{\uparrow}G(x,y) \subset \Sel_{p',r'}\{t \mapsto \partial^{\uparrow}f_t (x(t),y(t))\}.$ Equality holds if $\partial^{\uparrow}G(x,y) \neq \emptyset.$
		\end{theorem}
		\begin{proof}
			Put $f_0(t):=f_t(z_0(t)).$ From $G(z_0) \in \RR$ we have $f_0 \in L^1(T,\RR).$ As usual we identify $X_{p,r}^{*} \sim L^{p'}(T,Y^{*}) \times L^{r'}(T,Z^{*}).$ Consider $C:=\Sel_{p,r,1}\{ t \mapsto \epi f_t\}, \, e:=(z_0,f_0)$ and $A(z,a):=(z,\int_T a \dd \mu).$ Then $C$ is closed decomposable set with $A[C]=\epi G.$ Thus Lemma \ref{lemma:the-Giner-lemma} applies at $e$ and proves that if $\zeta \in \partial^{\uparrow}G(z_0),$ then $A^{*}(\zeta,-1)=(\zeta,-\ind_{T}) \in \CN_{C}(e).$ Using the normal cone decomposition with three finite exponents $p,r,1$ we deduce $(\zeta(t),-1) \in \CN_{\epi f_t}(z_0(t),f_0(t))$ a.e., which means $\zeta(t) \in \partial^{\uparrow}f_t(z_0(t))$ a.e., proving $\partial^{\uparrow}G(z_0) \subset \Sel_{p',r'}\{t \mapsto \partial^{\uparrow}f_t(z_0(t))\}.$
			
			\textit{II. The bounded case.} Assume $\partial^{\uparrow}G(z_0)\neq \emptyset.$ We will first prove the reverse inclusion under the additional assumption $0 < \mu(T) < \infty, \, K(t) \leq M, \, \rho(t) \geq 2R$ a.e. for some fixed $M \geq 0, \, R >0.$
			
			For each $t,$ define $r_R(t,\cdot)$ to be the retraction onto $z_0(t) + R \clBB_{Y \times Z}$ by
			$$
			r_R(t,w):=z_0(t) + \frac{R}{\max\{R, \norm{w- z_0(t)}_{Y \times Z}\}}(w-z_0(t)), \hspace{0.2cm} w \in Y \times Z.
			$$
			Restricted to that ball is the identity map and $w \mapsto r_R(t,w)$ is $2$-Lipschitz map 
			$$
			\norm{r_R(t,u)-r_R(t,v)}_{Y \times Z} \leq 2 \norm{u-v}_{Y \times Z}, \hspace{0.2cm} \forall u,v \in Y \times Z.
			$$
			Set $g_t(w):=f_t(r_R(t,w)), \, \Phi(z)(t):=g_t(z(t))$ and $F(z):=\int_T \Phi(z) \dd \mu.$ Since both retracted values lie in the ball where $f_t$ is $M$-Lipschitz, we have for a.e. $t$
			$$
			|\Phi(z)(t)-\Phi(w)(t)|\leq M \norm{r_R(t,z(t)) - r_R(t,w(t))}_{Y \times Z} \leq 2 M \norm{z(t) -w(t)}_{Y \times Z}.
			$$
			Also $|\Phi(z)(t)-f_0(t)| \leq M.R,$ so $\Phi(z) \in L^1(T,\RR).$
		  	Integrating the pointwise Lipschitz inequalities and applying Holder's inequality we estimate
			\begin{align*}
			\norm{\Phi(z)-\Phi(w)}_{L^1} &\leq 2 M \left(\int_T \norm{z_1 - w_1}_{Y} \dd \mu + \int_T \norm{z_2 - w_2}_{Z} \dd \mu \right) \\
			&\leq 2M \left( \mu(T)^{1/p'}\norm{z_1 - w_1}_{L^p} + \mu(T)^{1/r'}\norm{z_2 - w_2}_{L^r} \right)
			\end{align*}
			Thus $\Phi : X_{p,r} \to L^1(T,\RR)$ and $F$ are globally Lipschitz. Set 
			$$
			C_{\Phi}:=\{(z,a) \in X_{p,r} \times L^1(T,\RR) : a \geq \Phi(z) \, \text{a.e}\}.
			$$
			Then $C_{\Phi}$ is closed and decomposable. Proposition \ref{proposition:the-lipschitz-case} applies to $\Phi, \,C_{\Phi}$ at $e$ and yields
			$$
			\CT_{\epi F}(Ae)=A \left[ \CT_{C_{\Phi}}(e) \right].
			$$
			The retracted integrand agree with $f_t$ on $z_0(t)+R \clBB_{Y \times Z}.$ Their pointwise epigraphs therefore agree near $e(t),$ so $\CT_{\epi g_t}(e(t)) = \CT_{\epi f_t}(e(t)).$ Then we apply the tangent decomposability with three finite exponents $p,r,1$
			\begin{align*}
				\CT_{C_g}(e)=\Sel_{p,r,1}\{t \mapsto \CT_{\epi g_t}(e(t))\} = \Sel_{p,r,1}\{t \mapsto \CT_{\epi f_t}(e(t))\} = \CT_{C}(e).
			\end{align*}
			Thus
			\begin{equation} \label{eq:2-finite-exponents-proof}
				\CT_{\epi F}(Ae)=A \left[ \CT_{C}(e) \right].
			\end{equation}
			Let $\zeta \in \Sel_{p',r'}\{t \mapsto \partial^{\uparrow}f_t(z_0(t))\},$ i.e. 
			$$
			(\zeta,-\ind_T) \in \Sel_{p',r',\infty}\{t \mapsto \CN_{\epi f_t}(e(t))\}=\CN_{C}(e),
			$$
			since $C=\Sel_{p,r,1}\{t \mapsto \epi f_t\}.$  Hence $A^{*}(\zeta,-1)=(\zeta,-\ind_T) \in \CN_{C}(e).$ For any $v \in \CT_{\epi F}(Ae),$ (\ref{eq:2-finite-exponents-proof}) supplies $u \in \CT_{C}(e)$ with $v=Au.$ Consequently
			$$
			\left< (\zeta,-1),v \right> = \left< A^{*}(\zeta,-1),u\right> \leq 0.
			$$
			Thus $(\zeta,-1) \in \CN_{\epi F}(Ae),$ or equivalently $\zeta \in \partial^{\uparrow}F(z_0).$ The integrands of $F$ and $G$ agree on $z_0(t) + R \clBB_{Y \times Z},$ Proposition \ref{proposition:tangent-comparison} applies with radius $R/2$ and yields $\zeta \in \partial^{\uparrow}F(z_0) \subset \partial^{\uparrow}G(z_0).$ 
			
			\textit{III. The general measurable case.} Fix $\zeta_0 \in \partial^{\uparrow}G(z_0)$ and let $\zeta \in \Sel_{p',r'}\{t \mapsto \partial^{\uparrow}f_t(z_0(t))\}.$ Choose $T_n \uparrow T$ with $\mu(T_n) < \infty$ and put
			$$
			E_n:=T_n \cap \{t : K(t) \leq n\} \cap \{ t : \rho(t) \geq \frac{1}{n}\}.
			$$ 
			Then $E_n \uparrow T$ up to a null set. Finally, we restrict  to $X_{E_n}:=P_{E_n}X_{p,r}=L^p(E_n,Y) \times L^r(E_n,Z)$ and $G_{E_n}(z)=\int_{E_n}f_t(z(t)) \dd \mu$ whenever $z \in X_{E_n}.$ The identity
			$$
			G_{E_n}(w)=G(w + P_{T \setminus E_n}z_0) - \int_{T \setminus E_n} f_0 \dd \mu, \hspace{0.2cm} w \in X_{E_n},
			$$
			shows $G_{E_n}$ to be proper lower semicontinuous and finite at $P_{E_n}z_0.$ By Lemma \ref{lemma:the-pasting-lemma} (a) $\zeta_{0|X_{E_n}} \in \partial^{\uparrow}(P_{E_n}z_0).$ On each $E_n$ of positive measure, the bounded case applies with $M:=n$ and $R:=\frac{1}{2n}.$ Since $\zeta(t) \in \partial^{\uparrow}f_t(z_0(t))$ a.e. on $E_n,$ it follows $\zeta_{|X_{E_n}} \in \partial^{\uparrow} G_{E_n}(P_{E_n}z_0).$ Lemma (\ref{lemma:the-pasting-lemma}) (c) now yields
			$$
			\zeta_n:=P_{E_n}^{*}\zeta + P_{T \setminus E_n}^{*}\zeta_0 \in \partial^{\uparrow}G(z_0).
			$$
			Thus for every $z \in X_{p,r},$
			$$
			|\left<\zeta_n - \zeta, z\right>| =|\left<\zeta_0 - \zeta , P_{T \setminus E_n}z\right>| \leq \norm{\zeta_0 - \zeta} \norm{P_{T \setminus E_n}z}_{p,r} \to 0, \hspace{0.1cm} \text{as $n \to \infty.$}
			$$
			Hence the $\text{weak}^{*}$ closedness of the Clarke-Rockafellar subdifferential gives $\zeta \in \partial^{\uparrow}G(z_0)$ and finishes the proof.
		\end{proof}
		
			Note that a this approach (that is the use of Lemma \ref{lemma:combinatorial-argument} and Proposition \ref{proposition:tangent-comparison}) can be used to give another proof of Theorem \ref{theorem:infty-one-theorem}. The proof is more technical in that instance, so we choose to retain the already written one.
			
		\subsection*{Use of Artificial Intelligence tools} (I.) GPT-6.1 Sol contributed by suggesting the approach through Lemma \ref{lemma:exact-rule-arbitrary-sum-in-Banach-spaces}, which lead the author to Lemma \ref{lemma:the-pasting-lemma}. Ammounting to significantly extending Theorem \ref{theorem:infty-one-theorem} beyond essentially bounded $m : T \to [0,\infty),$ to simply measurable one. GPT-6.2 Sol was used to isolate Lemma \ref{lemma:combinatorial-argument} in an earlier form.
		
		(II.) These models were used as an assistance tools in the preparation of the bibliographical record, in providing informal proof checks and in language suggestions. 
		Overall amounting to accelaration of the natural research process and better quality of the manuscript. All relevant outputs, carried the author's original preprints, proofs,  sketches and ideas as input, and were studied, verified and followed up independently by the author who claims full responsibility for the contents of the paper.
	

\end{document}